\documentclass[a4paper]{amsart}
\usepackage{amscd, amssymb, color, booktabs, chemarrow}
\usepackage{myown}

\usepackage{harpoon}
\usepackage{newtxtext,newtxmath}

\title[Character Ranks and Degree Bounds]
{Character Ranks and Degree Bounds for Finite Symplectic Groups and Orthogonal Groups}
\author{Shu-Yen Pan}
\address{Department of Mathematics,
National Tsing Hua University, Hsinchu 300, Taiwan}
\email{sypan@math.nthu.edu.tw}

\keywords{theta rank, degree bound, eta correspondence, theta correspondence}
\subjclass[2020]{Primary: 20C33; Secondary: 20C15, 20G40}

\date{\today}

\begin{document}

\begin{abstract}
The dimension of an irreducible representation of a symplectic group or an orthogonal group
defined over a finite field of $q$ elements where $q$ is a power of an odd prime
is a polynomial in $q$.
In this article, we give the maximum value and the minimum value
of the degrees of the polynomials for irreducible representations of a given $\Theta$-rank.
\end{abstract}

\maketitle
\tableofcontents

\section{Introduction}

\subsection{}
Let $\bfG_n$ denote a symplectic group $\Sp_n$ or an orthogonal group $\rmO^\epsilon_n$
defined over a finite field $\bfF_q$ of odd characteristic.
Let $\Irr(G_n)$ denote the set of (isomorphism classes of the) irreducible representations of group $G_n$ of rational points
of $\bfG_n$.
For $\rho\in\Irr(G_n)$, a non-negative integer called the \emph{$\Theta$-rank},
denoted by $\Theta\text{\rm -rk}(\rho)$, is defined in \cite{gurevich-howe-rank}
(called the \emph{tensor rank} there).
It is known that $0\leq\Theta\text{\rm -rk}(\rho)\leq n$,
and $\Theta\text{\rm -rk}(\rho)$ is always even if $\bfG_n$ is an orthogonal group
(\cf.~\cite{pan-theta-rank}).
The $\Theta$-rank is an important invariant for the classification of $\Irr(G_n)$.
So a good estimation of lower bound or upper bound of $\dim(\rho)$ among the irreducible
representations of a given $\Theta$-rank could be useful for many applications.
For example, by estimating the bound $\dim(\rho)$ for $\rho$ of a given tensor rank $k$ Gurevich-Howe are able to
estimate the character ratio
\[
\frac{|\chi_\rho(g)|}{\dim(\rho)}
\]
where $g$ is in the minimal unipotent class of $\GL_n(q)$ and $\chi_\rho$ denotes the character of $\rho$
(\cf.~\cite{gurevich-howe-harmonic} theorem 2.2.1).
Therefore, our result should be helpful for generalizing Gurevich-Howe's estimation to symplectic groups or orthogonal groups.
This is the motivation of this work.

\subsection{}
For $\rho\in\Irr(G_n)$, it is known that $\dim(\rho)$ is a polynomial in $q$.
Because the degree is the most important invariant of a polynomial,
instead of considering $\dim(\rho)$ itself,
we will focus on the degree, denoted by $\deg_q(\rho)$, of the polynomial $\dim(\rho)$ in $q$.
The purpose of this article is to determine the values
\begin{align*}
\overline\deg_q(\bfG_n)^k
&= \max\{\,\deg_q(\rho)\mid\rho\in\Irr(G_n),\ \Theta\text{\rm -rk}(\rho)=k\,\}; \\
\underline\deg_q(\bfG_n)^k
&= \min\{\,\deg_q(\rho)\mid\rho\in\Irr(G_n),\ \Theta\text{\rm -rk}(\rho)=k\,\}
\end{align*}
for $\bfG_n=\Sp_n$ or $\rmO_n^\epsilon$.
Our results are the following theorems:

\begin{thm}\label{0607}
Suppose that $k,n$ are both even, $0\leq k\leq n$ and $\epsilon\in\{+,-\}$.
Then
\begin{align*}
\overline\deg_q(\rmO^\epsilon_n)^k &=\frac{1}{2}k(n-k-1)+\frac{1}{4}k^2\\
\underline\deg_q(\rmO^\epsilon_n)^k &=\begin{cases}
\frac{1}{2}k(n-k-1)+\frac{1}{8}k(k+2), & \text{if\/ $2n/3\leq k\leq n$};\\
\frac{1}{2}(3k-n-1)(n-k), & \text{if\/ $n/2<k<2n/3$};\\
\frac{1}{2}(3k-n-1)(n-k), & \text{if $k=n/2$ and $\epsilon=+$};\\
\frac{1}{2}(3k-n-1)(n-k)+(n-k-1), & \text{if $k=n/2$ and $\epsilon=-$};\\
\frac{1}{2}k(n-k-1), & \text{if\/ $0\leq k<n/2$}.
\end{cases}
\end{align*}
\end{thm}

\begin{thm}\label{0609}
Suppose that $n$ is even, and $0\leq k\leq n$.
\begin{enumerate}
\item[(i)] If $k$ is even, then
\begin{align*}
\overline\deg_q(\Sp_n)^k
&=\frac{1}{2}k(n-k+1)+\frac{1}{4}k(k-2),  \\
\underline\deg_q(\Sp_n)^k &=\begin{cases}
\frac{1}{2}k(n-k+1)+\frac{1}{8}k(k-2), & \text{if\/ $2(n+1)/3\leq k\leq n$};\\
\frac{1}{2}(3k-n-2)(n-k+1),
& \text{if\/ $(n+1)/2\leq k<2(n+1)/3$};\\
\frac{1}{2}k(n-k+1),
& \text{if\/ $0\leq k<(n+1)/2$}.
\end{cases}
\end{align*}

\item[(ii)] If $k$ is odd, then
\begin{align*}
\overline\deg_q(\Sp_n)^k
&=\frac{1}{2}k(n-k+1)+\frac{1}{4}(k-1)^2, \\
\underline\deg_q(\Sp_n)^k &=\begin{cases}
\frac{1}{2}k(n-k+1)+\frac{1}{8}(k-1)^2, & \text{if\/ $2n/3+1\leq k<n$};\\
\frac{1}{2}(3k-n-2)(n-k+1)+\frac{1}{2}(2k-n-2),
& \text{if\/ $n/2+1\leq k<2n/3+1$};\\
\frac{1}{2}k(n-k+1),
& \text{if\/ $1\leq k<n/2+1$}.
\end{cases}
\end{align*}
\end{enumerate}
\end{thm}

\begin{thm}\label{0611}
Suppose that $k$ is even, $n$ is odd, and $0\leq k<n$.
Then
\begin{align*}
\overline\deg_q(\SO_n)^k &=\frac{1}{2}k(n-k-1)+\frac{1}{4}k^2\\
\underline\deg_q(\SO_n)^k &=\begin{cases}
\frac{1}{2}k(n-k-1)+\frac{1}{8}k(k+2), & \text{if\/ $2n/3\leq k<n$};\\
\frac{1}{2}(3k-n-1)(n-k), & \text{if\/ $n/2\leq k<2n/3$};\\
\frac{1}{2}k(n-k-1), & \text{if\/ $0\leq k<n/2$}.
\end{cases}
\end{align*}
\end{thm}

\begin{rem}
\begin{enumerate}
\item An analogous results for $\GL_n(q)$ and $\rmU_n(q)$ can be found in \cite{gurevich-howe-harmonic} 
and \cite{pan-degree-unitary} respectively.

\item For $\rho\in\Irr(G_n)$ with $\Theta\text{\rm -rk}(\rho)=k$,
an upper bound and a lower bound of $\dim(\rho)$ are given by Guralnick-Larsen-Tiep in \cite{GLT02}.
Comparisons between their result and ours are given in Remark~\ref{0632} and Remark~\ref{0708}.
\end{enumerate}
\end{rem}

\subsection{}
The contents of this article are organized as follows.
In Section 2 we recall some basic results on the Lusztig parametrization of unipotent
characters of classical groups and on the finite theta correspondence of unipotent characters.
In Section 3, we define $\ell^*$-admissible and $\ell_*$-admissible unipotent characters and compute
the maximum and minimum degrees in $q$ of $\ell^*$-admissible and $\ell_*$-admissible unipotent characters.
In Section 4, we compute the maximum and minimum degrees in $q$ of unipotent characters of a given $\Theta$-rank.
In Section 5, we recall some basic results on Lusztig correspondence and $\underline\theta$-correspondence.
In the last three sections, we compute the values $\overline\deg_q(\bfG_n)^k$ and $\underline\deg_q(\bfG_n)^k$
for $\bfG_n=\rmO^\epsilon_n$ and $n$ even; $\bfG_n=\Sp_n$; and $\bfG_n=\SO_n$ and $n$ odd, respectively.

\section{Unipotent Characters}

\subsection{Basic notations}
Let $\bfG$ be a classical group defined over a finite field $\bfF_q$ where $q$ is a power of an
odd prime $p$.
Let $G$ denote the group of rational points of $\bfG$ and let $|G|_{p'}$ denote
the part of the order $|G|$ of $G$ prime to $p$.

For a polynomial $f$ in $q$, let $\deg_q(f)$ denote the degree of $f$.
Now $|G|_{p'}$ is a polynomial in $q$, and it is well known that
\[
\deg_q(|G|_{p'})=\begin{cases}
\frac{1}{2}n(n+1), & \text{if $\bfG=\rmU_n$};\\
\frac{1}{4}n^2, & \text{if $\bfG=\rmO^\epsilon_n$ and $n$ even};\\
\frac{1}{4}n(n+2), & \text{if $\bfG=\Sp_n,\SO_{n+1}$ and $n$ even}.
\end{cases}
\]
For an irreducible representation of $G$,
let $\deg_q(\rho)$ denote the degree of the polynomial $\dim(\rho)$ in $q$.

It is proved by Lusztig that the set $\Irr(G)$ admits a partition
\[
\Irr(G)=\bigcup_{(s)\subset(G^*)^0}\cale(G,(s))
\]
indexed by conjugacy classes $(s)$ of semisimple simple elements $s$ in the
connected component $(G^*)^0$ of the dual group $G^*$ of $G$.
Each $\cale(G,(s))$ is called a \emph{Lusztig series},
and the element in $\cale(G,(1))$ are called \emph{unipotent}.

\subsection{Unipotent characters of a symplectic group or an orthogonal group}
If $\mu=[\mu_1,\ldots,\mu_m]$ is a partition of $n$, we write $|\mu|=\mu_1+\cdots+\mu_m=n$.
An ordered pair $\sqbinom{\mu}{\nu}$ of two partitions is called a \emph{bi-partition} of $n$ if
$|\mu|+|\nu|=n$.
The set of bi-partitions of $n$ is denoted by $\calp_2(n)$.
For $\sqbinom{\mu}{\nu}\in\calp_2(n)$, we define its \emph{transpose} by
$\sqbinom{\mu}{\nu}^\rmt=\sqbinom{\nu}{\mu}$.

A $\beta$-set $A=\{a_1,a_2,\ldots,a_m\}$ is a finite set (possibly empty) of non-negative integers
written in strictly decreasing order, i.e, $a_1>a_2>\cdots>a_m$.
A \emph{symbol}
\[
\Lambda=\binom{a_1,a_2,\ldots,a_{m_1}}{b_1,b_2,\ldots,b_{m_2}}.
\]
is an ordered pair of two $\beta$-sets.
For a symbol $\Lambda=\binom{A}{B}=\binom{a_1,a_2,\ldots,a_{m_1}}{b_1,b_2,\ldots,b_{m_2}}$,
we define its \emph{transpose} by $\Lambda^\rmt=\binom{B}{A}$,
and we define its \emph{defect} and \emph{rank} by
\begin{align}\label{0201}
\begin{split}
{\rm def}(\Lambda) &= m_1-m_2, \\
{\rm rk}(\Lambda) &= \sum_{i=1}^{m_1}a_i+\sum_{j=1}^{m_2}b_j
-\left\lfloor\left(\frac{m_1+m_2-1}{2}\right)^2\right\rfloor.
\end{split}
\end{align}
On the set of all symbols, we define an equivalence relation generated by
\[
\binom{a_1,a_2,\ldots,a_{m_1}}{b_1,b_2,\ldots,b_{m_2}}\sim
\binom{a_1+1,a_2+1,\ldots,a_{m_1}+1,0}{b_1+1,b_2+1,\ldots,b_{m_2}+1,0}.
\]
It is not difficult to see that ranks and defects are invariant in an equivalence class.
The set of equivalence classes of symbols is denoted by $\cals$.

We define a mapping from the set of symbols to the set of bi-partitions by
\begin{equation}
\Upsilon\colon\binom{a_1,\ldots,a_{m_1}}{b_1,\ldots,b_{m_2}}\mapsto
\sqbinom{a_1-(m_1-1),a_2-(m_1-2),\ldots,a_{m_1-1}-1,a_{m_1}}
{b_1-(m_2-1),b_2-(m_2-2),\ldots,b_{m_2-1}-1,b_{m_2}}.
\end{equation}
It is easy to see that $\Upsilon(\Lambda_1)=\Upsilon(\Lambda_2)$ if $\Lambda_1\sim\Lambda_2$.
Moreover, we can check that
\[
{\rm rk}(\Lambda)
=|\Upsilon(\Lambda)|+\biggl\lfloor\biggl(\frac{{\rm def}(\Lambda)}{2}\biggr)^2\biggr\rfloor.
\]

For a symplectic group or an orthogonal group $\bfG=\Sp_n$ or $\rmO^\epsilon_n$ where $n$ is even,
we define the following sets of (equivalence classes of) symbols:
\begin{align*}
\cals_{\rmO^+_n}
&= \{\,\Lambda\in\cals\mid{\rm rk}(\Lambda)=n/2,\ {\rm def}(\Lambda)\equiv 0\pmod 4\,\};\\
\cals_{\Sp_n}
&= \{\,\Lambda\in\cals\mid{\rm rk}(\Lambda)=n/2,\ {\rm def}(\Lambda)\equiv 1\pmod 4\,\};\\
\cals_{\rmO^-_n}
&= \{\,\Lambda\in\cals\mid{\rm rk}(\Lambda)=n/2,\ {\rm def}(\Lambda)\equiv 2\pmod 4\,\}.
\end{align*}
By Lusztig, there exists a parametrization $\cals_\bfG$ to $\cale(G,(1))$ denoted by $\Lambda\mapsto\rho_\Lambda$.
Then we define $\deg_q(\Lambda)=\deg_q(\rho_\Lambda)$.

For $\Lambda=\binom{a_1,a_2,\ldots,a_{m_1}}{b_1,b_2,\ldots,b_{m_2}}$,
we rewrite the set of entries $\{a_1,a_2,\ldots,a_{m_1}\}\sqcup\{b_1,b_2,\ldots,b_{m_2}\}$ as
$\{z_1,z_2,\ldots,z_m\}$ such that $z_1\geq z_2\geq\cdots\geq z_m$ where $m=m_1+m_2$.
From Lusztig's result in \cite{lg}, we have the following lemma (\cf.~\cite{pan-eta} lemma~2.13):

\begin{lem}\label{0202}
Let $\bfG_n=\Sp_n$ or $\rmO^\epsilon_n$ where $n$ is even,
and let $\Lambda\in\cals_{\bfG_n}$.
Then 
\begin{multline*}
\deg_q(\Lambda) = \sum_{i=1}^m (m-i)z_i-z_i(z_i+1) \\
+\begin{cases}
\frac{1}{4}n(n+2)-\frac{1}{24}(m-1)(m-3)(2m-1), & \text{if $m$ is odd};\\
\frac{1}{4}n^2-\frac{1}{24}m(m-2)(2m-5), & \text{if $m$ is even}.
\end{cases}
\end{multline*}
\end{lem}

The following lemma is from \cite{pan-eta} lemma~2.18:
\begin{lem}\label{0204}
Let $\Lambda,\Lambda'$ be two symbols of rank $n$, with entries $z_1,z_2,\ldots,z_m$ and
$z'_1,\ldots,z'_m$ for some $m$, respectively.
Suppose that there are two indices $k<l$ such that $z'_k=z_k+1$, $z'_l=z_l-1$,
and $z'_i=z_i$ for every $i\neq k,l$.
Then $\deg_q(\Lambda')<\deg_q(\Lambda)$.
\end{lem}

\begin{exam}
It is known
$\cals_{\Sp_4}=\bigl\{\binom{2}{-},\binom{2,0}{1},\binom{2,1}{0},\binom{1,0}{2},\binom{-}{2,1,0},\binom{2,1,0}{2,1}\bigr\}$.
Now $\binom{2}{-}\sim\binom{4,1,0}{1,0}$, $\binom{2,0}{1}\sim\binom{3,1,0}{2,0}$,
$\binom{2,1}{0}\sim\binom{3,2,0}{1,0}$, $\binom{1,0}{2}\sim\binom{2,1,0}{3,0}$,
$\binom{-}{2,1,0}\sim\binom{0}{3,2,1,0}$.
Then by Lemma~\ref{0204}, we have
\[
\textstyle
\deg_q\binom{2}{-}
<\deg_q\binom{2,0}{1}
=\deg_q\binom{2,1}{0}
=\deg_q\binom{1,0}{2}
=\deg_q\binom{-}{2,1,0}
<\deg_q\binom{2,1,0}{2,1}.
\]
\end{exam}

\subsection{Theta correspondence of unipotent representations}
Let $(\bfG_k,\bfG'_n)=(\rmO^\epsilon_k,\Sp_n)$ or $(\Sp_k,\rmO^\epsilon_n)$ be a reductive dual pair
of a symplectic group and an orthogonal group where both $k,n$ are even.
For $\Lambda\in\cals_{\bfG_k}$ and $\Lambda'\in\cals_{\bfG'_n}$,
we write $\Upsilon(\Lambda)=\sqbinom{\mu}{\nu}$ and $\Upsilon(\Lambda')=\sqbinom{\mu'}{\nu'}$.
Now we define a relation $\calb_{\bfG_k,\bfG'_n}$ between $\cals_{\bfG_k}$ and $\cals_{\bfG'_{n'}}$ as
follows:
\begin{itemize}
\item if $\epsilon=+$, we define
\[
\calb_{\bfG_k,\bfG'_n} =\{\,(\Lambda,\Lambda')\in\cals_{\bfG_k}\times\cals_{\bfG'_n}
\mid\nu\preccurlyeq\mu',\ \nu'\preccurlyeq\mu,\ {\rm def}(\Lambda')=-{\rm def}(\Lambda)+1\,\};
\]

\item if $\epsilon=-$, we define
\[
\calb_{\bfG_k,\bfG'_n} =\{\,(\Lambda,\Lambda')\in\cals_{\bfG_k}\times\cals_{\bfG'_n}
\mid\mu\preccurlyeq\nu',\ \mu'\preccurlyeq\nu,\ {\rm def}(\Lambda')=-{\rm def}(\Lambda)-1\,\}
\]
\end{itemize}
where the relation $\mu\preccurlyeq\nu$ for $\mu=[\mu_1,\mu_2,\ldots]$ and $\nu=[\nu_1,\nu_2,\ldots]$
is given by
\begin{equation}
\mu\preccurlyeq\nu\quad\text{ if \ }\nu_1\geq\mu_1\geq\nu_2\geq\mu_2\geq\cdots.
\end{equation}

It is known that the Weil representation $\omega^\psi_{\bfG_k,\bfG'_n}$ (with respect to a nontrivial additive character $\psi$
of $\bfF_q$) for the dual pair $(\bfG_k,\bfG'_n)$ can be written as
\[
\omega^\psi_{\bfG_k,\bfG'_n}=\bigoplus_{\rho\in\Irr(G_k),\ \rho'\in\Irr(G'_n)}m_{\rho,\rho'}\rho\otimes\rho'
\]
where $m_{\rho,\rho'}=1,0$.
Then we define a relation
\[
\Theta^\psi_{\bfG_k,\bfG'_n}=\{\,(\rho,\rho')\in\Irr(G_k)\times\Irr(G'_n)\mid m_{\rho,\rho'}\neq 0\,\}
\]
called the \emph{$\Theta$-correspondence} for the pair $(\bfG_k,\bfG'_n)$.
It is known that the unipotent representations are preserved by the $\Theta$-correspondence
(\cf.\ \cite{adams-moy}) and the unipotent part of the correspondence is given by
\[
\Theta_{\bfG_k,\bfG'_n,1}
:=\Theta^\psi_{\bfG_k,\bfG'_n}\cap(\cale(G_k,(1))\times\cale(G'_n,(1)))
=\sum_{(\Lambda,\Lambda')\in\calb_{\bfG_k,\bfG'_n}}\rho_\Lambda\otimes\rho_{\Lambda'}
\]
(\cf.~\cite{pan-finite-unipotent}).

For $(\Lambda,\Lambda')\in\calb_{\bfG_k,\bfG'_n}$, we define an integer
\[
\tau
=|\Upsilon(\Lambda')|-|\Upsilon(\Lambda)|
=\frac{1}{2}(n-k)-\biggl\lfloor\biggl(\frac{{\rm def}(\Lambda')}{2}\biggr)^2\biggr\rfloor
+\biggl\lfloor\biggl(\frac{{\rm def}(\Lambda)}{2}\biggr)^2\biggr\rfloor.
\]
If $\tau\geq 0$,
as in \cite{pan-eta},
$\underline\theta(\Lambda)$ is defined to be the symbol in $\cals_{\bfG'_n}$
such that
\begin{equation}\label{0301}
\Upsilon(\underline\theta(\Lambda))
=\begin{cases}
\Upsilon(\Lambda)^\rmt\cup\sqbinom{\tau}{-}, & \text{if $\epsilon=+$};\\
\Upsilon(\Lambda)^\rmt\cup\sqbinom{-}{\tau}, & \text{if $\epsilon=-$}.
\end{cases}
\end{equation}
Moreover, we define $\underline\theta(\rho_\Lambda)=\rho_{\underline\theta(\Lambda)}$
for $\rho_\Lambda\in\cale(G_k,(1))$.
It is not difficult to see that $(\Lambda,\underline\theta(\Lambda))\in\calb_{\bfG_k,\bfG'_n}$
and hence $(\rho_\Lambda,\underline\theta(\rho_\Lambda))\in\Theta_{\bfG_k,\bfG'_n,1}$.

\section{Degree Bounds of Admissible Symbols}

\subsection{$\ell^*$-admissible and $\ell_*$-admissible symbols}\label{0305}
Let $\bfG_k$ be $\Sp_k$ or $\rmO^\epsilon_k$ where $k$ is a non-negative even integer.
Let $\Lambda$ be a symbol in $\cals_{\bfG_k}$ and write
\begin{equation}\label{0309}
\Lambda=\binom{a_1,a_2,\ldots,a_{m_1}}{b_1,b_2,\ldots,b_{m_2}},\qquad
\Upsilon(\Lambda)=\sqbinom{\mu_1,\mu_2,\ldots,\mu_{m_1}}{\nu_1,\nu_2,\ldots,\nu_{m_2}}.
\end{equation}
Then
\begin{equation}\label{0314}
{\rm def}(\Lambda)
=m_1-m_2=\begin{cases}
4d, & \text{if $\bfG_k=\rmO^+_k$};\\
4d+1, & \text{if $\bfG_k=\Sp_k$};\\
4d-2, & \text{if $\bfG_k=\rmO^-_k$}
\end{cases}
\end{equation}
for some $d\in\bbZ$.
For a non-negative even integer $\ell$,
a symbol $\Lambda\in\cals_{\bfG_k}$ with ${\rm def}(\Lambda)$ given in (\ref{0314}) is called
\emph{$\ell^*$-admissible} for the dual pair $(\bfG_k,\bfG')$ if the following conditions hold:
\begin{equation}\label{0317}
\begin{cases}
\mu_1\leq \ell/2-2d\text{ and }\nu_1\leq \ell/2+2d, & \text{if $(\bfG_k,\bfG')=(\Sp_k,\rmO^+_{\rm even})$};\\
\mu_1\leq \ell/2-2d-1\text{ and }\nu_1\leq \ell/2+2d+1, & \text{if $(\bfG_k,\bfG')=(\Sp_k,\rmO^-_{\rm even})$};\\
\mu_1\leq \ell/2-2d+1\text{ and }\nu_1\leq \ell/2+2d, & \text{if $(\bfG_k,\bfG')=(\rmO^\epsilon_k,\Sp)$}.
\end{cases}
\end{equation}
A unipotent representation $\rho_\Lambda\in\cale(G_k,(1))$ is called \emph{$\ell^*$-admissible}
if $\Lambda$ is $\ell^*$-admissible.

Let $\bfG_n'$ be $\Sp_n$ or $\rmO^\epsilon_n$ where $n$ is a non-negative even integer.
Let $\Lambda'$ be a symbol in $\cals_{\bfG_n'}$ and write
\begin{equation}\label{0310}
\Lambda'=\binom{a'_1,a'_2,\ldots,a'_{m'_1}}{b'_1,b'_2,\ldots,b'_{m'_2}},\qquad
\Upsilon(\Lambda')=\sqbinom{\mu'_1,\mu'_2,\ldots,\mu'_{m'_1}}{\nu'_1,\nu'_2,\ldots,\nu'_{m'_2}}.
\end{equation}
Then
\begin{equation}\label{0311}
{\rm def}(\Lambda')
=m'_1-m'_2=\begin{cases}
4d', & \text{if $\bfG_n'=\rmO^+_n$};\\
4d'+1, & \text{if $\bfG_n'=\Sp_n$};\\
4d'-2, & \text{if $\bfG_n'=\rmO^-_n$}
\end{cases}
\end{equation}
for some $d'\in\bbZ$.
Then a symbol $\Lambda'\in\cals_{\bfG_n'}$ with ${\rm def}(\Lambda')$ given in (\ref{0311}) is called
\emph{$\ell_*$-admissible} for the dual pair $(\bfG,\bfG'_n)$ if the following conditions hold:
\begin{equation}\label{0312}
\begin{cases}
\mu'_1\leq \ell/2-2d'\text{ and }\nu'_1\leq \ell/2+2d',
& \text{if $(\bfG,\bfG_n')=(\Sp,\rmO^+_n)$};\\
\mu'_1\leq \ell/2-2d'+1\text{ and }\nu'_1\leq \ell/2+2d'-1,
& \text{if $(\bfG,\bfG_n')=(\Sp,\rmO^-_n)$};\\
\mu'_1\leq \ell/2-2d'\text{ and }\nu'_1\leq \ell/2+2d'+1,
& \text{if $(\bfG,\bfG_n')=(\rmO^\epsilon_{\rm even},\Sp_n)$}.
\end{cases}
\end{equation}
A unipotent representation $\rho_{\Lambda'}\in\cale(G_n',(1))$ is called \emph{$\ell_*$-admissible}
if $\Lambda'$ is $\ell_*$-admissible.

For a dual pair $(\bfG,\bfG')$ and a non-negative even integer $\ell$, we define
\begin{align}
\begin{split}
\underline\deg_q(\bfG)_{1,\ell^*} &=\min\{\,\deg_q(\rho_\Lambda)\mid\Lambda\in\cals_\bfG,\ \text{$\Lambda$ is $\ell^*$-admissible}\,\}, \\
\underline\deg_q(\bfG')_{1,\ell_*} &=\min\{\,\deg_q(\rho_{\Lambda'})\mid\Lambda'\in\cals_{\bfG'},\ \text{$\Lambda'$ is $\ell_*$-admissible}\,\}.
\end{split}
\end{align}
The following proposition is from \cite{pan-degree-difference}:

\begin{prop}\label{0407}
Let $(\bfG_k,\bfG_n')=(\rmO^\epsilon_k,\Sp_n)$ or $(\Sp_k,\rmO^\epsilon_n)$ where $k,n$ are both even, 
and $k\leq n$.
\begin{enumerate}
\item[(i)] If $\rho'\in\cale(G_n',(1))$ is $(n-k)_*$-admissible,
then $\Theta\text{\rm -rk}(\rho')\geq k$.

\item[(ii)] If $\rho\in\cale(G_k,(1))$ is $(n-k)^*$-admissible,
then $\underline\theta(\rho)$ is defined and of\/ $\Theta$-rank $k$.

\item[(iii)] A unipotent representation $\rho'$ of\/ $\rmO^\epsilon_n(q)$ is of\/ $\Theta$-rank $k$ if and only if
there is a linear character $\chi'$ of\/ $\rmO^\epsilon_n(q)$ such that
$\rho'\chi'=\underline\theta(\rho)$ for some $(n-k)^*$-admissible representation $\rho\in\cale(\Sp_k(q),(1))$.
Moreover,
\begin{equation}\label{0405}
\deg_q(\rho')=\deg_q(\rho)+\frac{1}{2}k(n-k-1).
\end{equation}

\item[(iv)] A unipotent representation $\rho'$ of\/ $\Sp_n(q)$ is of\/ $\Theta$-rank $k$ if and only if
$\rho'=\underline\theta(\rho)$ for some $(n-k)^*$-admissible representation $\rho\in\cale(\rmO^\epsilon_k(q),(1))$
for some $\epsilon\in\{+,-\}$.
Moreover,
\begin{equation}\label{0406}
\deg_q(\rho')=\deg_q(\rho)+\frac{1}{2}k(n-k+1).
\end{equation}
\end{enumerate}
\end{prop}

\subsection{Minimal $\ell^*$-admissible symbols}
Let $(\bfG,\bfG')$ be $(\Sp,\rmO^\epsilon_{\rm even})$ or $(\rmO^\epsilon_{\rm even},\Sp)$,
and let $\ell$ be a non-negative even integer.

\begin{lem}\label{0510}
Let $\Lambda\in\cals_\bfG$ be $\ell^*$-admissible.
Then there exists an $\ell^*$-admissible $\Lambda'\in\cals_\bfG$
such that $\deg_q(\rho_{\Lambda'})=\deg_q(\rho_\Lambda)$ and
${\rm def}(\Lambda')=1$ (resp.\ $0,-2$) when $\bfG=\Sp$ (resp.\ $\rmO^+_{\rm even},\rmO^-_{\rm even}$).
\end{lem}
\begin{proof}
First suppose that $(\bfG,\bfG')=(\Sp,\rmO^+_{\rm even})$,
and $\Lambda=\binom{a_1,a_2,\ldots,a_{m_1}}{b_1,b_2,\ldots,b_{m_2}}$,
$\Upsilon(\Lambda)=\sqbinom{\mu_1,\mu_2,\ldots,\mu_{m_1}}{\nu_1,\nu_2,\ldots,\nu_{m_2}}$.
Now ${\rm def}(\Lambda)=m_1-m_2=4d+1$ for some $d\in\bbZ$.
The assumption that $\Lambda$ is $\ell^*$-admissible means that
$\mu_1=a_1-m_1+1\leq\ell/2-2d$ and $\nu_1=b_1-m_2+1\leq\ell/2+2d$.

Recall that the entries not in $\{a_1,a_2,\ldots,a_{m_1}\}\cap\{b_1,b_2,\ldots,b_{m_2}\}$
are called ``\emph{singles}''.
Now we define a new symbol
$\Lambda'=\binom{a'_1,a_2',\ldots,a'_{m_1-2d}}{b'_1,b'_2,\ldots,b'_{m_2+2d}}$,
$\Upsilon(\Lambda')=\sqbinom{\mu'_1,\mu'_2,\ldots,\mu'_{m_1-2d}}{\nu'_1,\nu'_2,\ldots,\nu'_{m_2+2d}}$
as follows.
\begin{enumerate}
\item Suppose that $d>0$.
Let $\Lambda'$ be obtained from $\Lambda$ by moving smallest $2d$ singles from the first row to the second row.
Hence ${\rm def}(\Lambda')=1$ and the entry $a_1$ is still in the first row of $\Lambda'$.
Then
\begin{align*}
\mu'_1 &\leq a_1-(m_1-2d)+1\leq \frac{\ell}{2} \\
\nu'_1 &\leq\max\{(a_1-1)-(m_2+2d)+1,b_1-(m_2+2d)+1\}\leq \frac{\ell}{2}
\end{align*}

\item If $d<0$, $\Lambda'$ is obtained from $\Lambda$ by moving $-2d$ smallest singles from the second row to the first row.
Hence ${\rm def}(\Lambda')=1$.
Then
\begin{align*}
\mu'_1 &\leq\max\{(b_1-1)-(m_1+2d)+1,a_1-(m_1+2d)+1\}\leq \frac{\ell}{2} \\
\nu'_1 &\leq b_1-(m_2+2d)+1\leq \frac{\ell}{2}
\end{align*}
\end{enumerate}
For both cases, we see that $\Lambda'$ is still $\ell^*$-admissible.
Because $\Lambda'$ and $\Lambda$ have the same entries, 
by Lemma~\ref{0202} they must have the same degree in $q$.

The proofs for cases $(\Sp,\rmO^-_{\rm even})$, $(\rmO^+_{\rm even},\Sp)$ or $(\rmO^-_{\rm even},\Sp)$
are similar and omitted.
\end{proof}

\begin{exam}
Consider the dual pair $(\Sp_{24},\rmO^+_n)$ for some even $n$.
Let $\Lambda=\binom{-}{6,5,4,3,2,1,0}\in\cals_{\Sp_{24}}$.
Then ${\rm def}(\Lambda)=-7=4(-2)+1$ and $\Upsilon(\Lambda)=\sqbinom{-}{-}$.
Now we need $0=\nu_1\leq\ell/2+2(-2)$, i.e., $\ell\geq 8$.
Hence $\Lambda$ is $8^*$-admissible.
Consider $\Lambda'=\binom{3,2,1,0}{6,5,4}$, $\Upsilon(\Lambda')=\sqbinom{-}{4,4,4}$,
${\rm def}(\Lambda')=1=4\times 0+1$ and $\nu_1'=4\leq 8/2+2\times 0$.
The symbol $\Lambda'$ is again $8$-admissible.
Because $\Lambda'$ has the same entries as $\Lambda$,
we know that $\deg_q(\Lambda')=\deg_q(\Lambda)$.
\end{exam}

We want to find a symbol $\Lambda_k\in\cals_{\bfG_k}$ such that $\Lambda_k$ is $\ell^*$-admissible and
$\deg_q(\Lambda_k)$ is as small as possible.
On one hand, to let $\Lambda_k$ be $\ell^*$-admissible,
the entries in $\Lambda_k$ need to satisfy the upper bound conditions in Subsection~\ref{0305},
on the other hand, from Lemma~\ref{0204}, to make $\deg_q(\Lambda_k)$ as small as possible,
we need to keep the entries in $\Lambda_k$ as large as possible.

\subsubsection{}\label{0325}
Consider the dual pair $(\bfG_k,\bfG')=(\Sp_k,\rmO^+_{\rm even})$ where $k$ is even.
Let $\Lambda_k$ be an $\ell^*$-admissible symbol of defect $1$ and rank $k/2$ defined
recursively as follows.
Note that now we need $\mu_1\leq\ell/2$ and $\nu_1\leq\ell/2$ from Subsection~\ref{0305}.

\begin{itemize}
\item If $0\leq k<\ell$, let $\Upsilon(\Lambda_k)=\sqbinom{k/2}{-}$, i.e.,
$\Lambda_k=\binom{k/2}{-}$;
clearly, $\deg_q(\Lambda_k)=0$.

\item If $\ell\leq k<2\ell$, let $\Upsilon(\Lambda_k)=\sqbinom{\ell/2}{(k-\ell)/2}$,
i.e., $\Lambda_k=\binom{\ell/2+1,0}{(k-\ell)/2}$.
Now $\binom{(k-\ell)/2}{0}\in\cals_{\rmO^+_{k-\ell}}$ and is $\ell^*$-admissible,
then by (\ref{0405}),
we have $\deg_q(\Lambda_k)=(k-\ell)(\ell+1)/2$.

\item If $2\ell\leq k$, let
$\Upsilon(\Lambda_k)=\sqbinom{\ell/2}{\ell/2}\cup\Upsilon(\Lambda_{k-2\ell})$.
Then
\begin{align*}
\deg_q(\Lambda_k)
&= \frac{1}{2}(k-\ell)(\ell+1)+\frac{1}{2}(k-2\ell)(\ell-1)+\deg_q(\Lambda_{k-2\ell}) \\
&= \frac{1}{2}\ell(2(k-2\ell)+\ell+1)+\deg_q(\Lambda_{k-2\ell}).
\end{align*}
\end{itemize}

\subsubsection{}
Consider the dual pair $(\bfG_k,\bfG')=(\Sp_k,\rmO^-_{\rm even})$.
Let $\Lambda_k$ be an $\ell^*$-admissible symbol of defect $1$ and rank $k/2$ defined
recursively as follows.
Note that now we need $\mu_1\leq\ell/2-1$ and $\nu_1\leq\ell/2+1$ from Subsection~\ref{0305}.

\begin{itemize}
\item If $0\leq k<\ell$, let $\Upsilon(\Lambda_k)=\sqbinom{k/2}{-}$, i.e.,
$\Lambda=\binom{k/2}{-}$;
clearly, $\deg_q(\Lambda_k)=0$.

\item If $k=\ell$, let $\Lambda_k=\binom{\ell/2,0}{1}$ and then
$\Upsilon(\Lambda_k)=\sqbinom{\ell/2-1}{1}$.
Now $\binom{1}{0}\in\cals_{\rmO^+_2}$ and is $(\ell-2)^*$-admissible,
then by (\ref{0405}), we have $\deg_q(\Lambda_k)=\ell-1$.

\item If $\ell<k<2\ell$,
let $\Lambda_k=\binom{(k-\ell)/2,0}{\ell/2+1}$ and then 
$\Upsilon(\Lambda_k)=\sqbinom{(k-\ell)/2-1}{\ell/2+1}$.
Now $\binom{-}{(k-\ell)/2,0}\in\cals_{\rmO^-_{k-\ell}}$ and is $\ell^*$-admissible,
then by (\ref{0405}), $\deg_q(\Lambda_k)=(k-\ell)(\ell+1)/2$.

\item If $2\ell\leq k$, let
$\Upsilon(\Lambda_k)=\sqbinom{\ell/2-1}{\ell/2+1}\cup\Upsilon(\Lambda_{k-2\ell})$.
Then by (\ref{0405}),
\begin{align*}
\deg_q(\Lambda_k)
&= \frac{1}{2}(k-\ell)(\ell+1)+\frac{1}{2}(k-2\ell)(\ell-1)+\deg_q(\Lambda_{k-2\ell}) \\
&= \frac{1}{2}\ell(2k-3\ell+1)+\deg_q(\Lambda_{k-2\ell}).
\end{align*}
\end{itemize}

\subsubsection{}\label{0324}
Consider the dual pair  $(\bfG_k,\bfG')=(\rmO^+_k,\Sp)$ where $k$ is even.
Let $\Lambda_k$ be an $\ell^*$-admissible symbol of defect $0$ and rank $k/2$ defined
recursively as follows.
Note that we need $\mu_1\leq\ell/2+1$ and $\nu_1\leq\ell/2$
from Subsection~\ref{0305}.

\begin{itemize}
\item If $0\leq k<\ell+2$, let $\Upsilon(\Lambda_k)=\sqbinom{k/2}{-}$, i.e.,
$\Lambda_k=\binom{k/2}{0}\in\cals_{\rmO^+_k}$.
Clearly, $\Lambda_k$ is $\ell^*$-admissible and $\deg_q(\Lambda_k)=0$.

\item If $\ell+2\leq k<2\ell+2$,
now $\Upsilon(\binom{\ell/2+2,(k-\ell)/2-1}{1,0})=\sqbinom{\ell/2+1,(k-\ell)/2-1}{-}$,
$\Upsilon(\binom{\ell/2+1}{(k-\ell)/2-1})=\sqbinom{\ell/2+1}{(k-\ell)/2-1}$,
and it is not difficult to see that
$\deg_q\binom{\ell/2+1}{(k-\ell)/2-1}<\deg_q\binom{\ell/2+2,(k-\ell)/2-1}{1,0}$.
So we define $\Lambda_k=\binom{\ell/2+1}{(k-\ell)/2-1}$.
Now $\binom{(k-\ell)/2-1}{-}\in\cals_{\Sp_{k-\ell-2}}$
and $\deg_q\binom{(k-\ell)/2-1}{-}=0$.
Then by (\ref{0406}), we have $\deg_q(\Lambda_k)=(k-\ell-2)(\ell+1)/2$.

\item
If $2\ell+2\leq k$, then clearly $\Lambda_k$ satisfies the recursive relation,
\[
\Upsilon(\Lambda_k)=\textstyle\sqbinom{\ell/2+1}{\ell/2}\cup\Upsilon(\Lambda_{k-2\ell-2}).
\]
Then
\begin{align*}
\deg_q(\Lambda_k)
&= \frac{1}{2}(k-\ell-2)(\ell+1)+\frac{1}{2}(k-2\ell-2)(\ell+1)+\deg_q(\Lambda_{k-2\ell-2}) \\
&= \frac{1}{2}(\ell+1)(2k-3\ell-4)+\deg_q(\Lambda_{k-2\ell-2}).
\end{align*}
\end{itemize}

\subsubsection{}
Consider the dual pair  $(\bfG_k,\bfG')=(\rmO^-_k,\Sp)$ where $k$ is even.
Let $\Lambda_k$ be an $\ell^*$-admissible symbol of defect $-2$ and rank $k/2$ defined
recursively as follows.
Note that we will keep $\mu_1\leq\ell/2+1$ and $\nu_1\leq\ell/2$
from Subsection~\ref{0305}.

\begin{itemize}
\item If $0\leq k<\ell+2$, let $\Upsilon(\Lambda_k)=\sqbinom{-}{k/2-1}$, i.e.,
$\Lambda_k=\binom{-}{k/2,0}$.
Clearly, $\Lambda_k$ is $\ell^*$-admissible and $\deg_q(\Lambda_k)=0$.

\item If $\ell+2\leq k<2\ell+2$,
now $\Upsilon(\binom{-}{\ell/2+1,(k-\ell)/2-1})=\sqbinom{-}{\ell/2,(k-\ell)/2-1}$,
$\Upsilon(\binom{(k-\ell)/2-1}{\ell/2+2,1,0})=\sqbinom{(k-\ell)/2-1}{\ell/2}$,
and it is not difficult to see that
$\deg_q\binom{-}{\ell/2+1,(k-\ell)/2-1}<\deg_q\binom{(k-\ell)/2-1}{\ell/2+2,1,0}$.
So we define $\Lambda_k=\binom{-}{\ell/2+1,(k-\ell)/2-1}$.
Now $\binom{(k-\ell)/2-1}{-}\in\cals_{\Sp_{k-\ell-2}}$,
$\deg_q\binom{(k-\ell)/2-1}{-}=0$.
Then by (\ref{0406}), we have $\deg_q(\Lambda_k)=(k-\ell-2)(\ell+1)/2$.

\item
If $2\ell+2\leq k$, then clearly $\Lambda_k$ satisfies the recursive relation,
\[
\Upsilon(\Lambda_k)=\textstyle\sqbinom{\ell/2+1}{\ell/2}\cup\Upsilon(\Lambda_{k-2\ell-2}).
\]
Then
\begin{align*}
\deg_q(\Lambda_k)
&= \frac{1}{2}(k-\ell-2)(\ell+1)+\frac{1}{2}(k-2\ell-2)(\ell+1)+\deg_q(\Lambda_{k-2\ell-2}) \\
&= \frac{1}{2}(\ell+1)(2k-3\ell-4)+\deg_q(\Lambda_{k-2\ell-2}).
\end{align*}
\end{itemize}

\begin{cor}\label{0323}
Let $\ell$ be a positive even integer if\/ $\bfG_k=\Sp_k$;
a non-negative even integer if\/ $\bfG_k=\rmO^\epsilon_k$,
and let $\Lambda_k$ be given as above.
Then $\underline\deg_q(\bfG_k)_{1,\ell^*}=\deg_q(\Lambda_k)$.
\end{cor}
\begin{proof}
From the construction of $\Lambda_k$, we see that $\Lambda_k$ is $\ell^*$-admissible.
Moreover, by Lemma~\ref{0204}, we that $\Lambda_k$ has the minimal degree in $q$ among all
$\ell^*$-admissible symbols in $\cals_{\bfG_k}$.
\end{proof}

\subsection{Degree bound of $\ell^*$-admissible unipotent characters}

\begin{lem}\label{0318}
Let $k$ be a non-negative even integer, and let $\ell$ be a positive even integer.
Suppose that $k\equiv k_0\pmod{\ell}$ and $0\leq k_0<\ell$.
\begin{enumerate}
\item Suppose that $(\bfG_k,\bfG')=(\Sp_k,\rmO^+_{\rm even})$.
Then
\[
\underline\deg_q(\Sp_k)_{1,\ell^*}=\frac{1}{4}(k-k_0)(k-\ell+k_0+1)+\begin{cases}
0, & \text{if\/ $\lfloor k/\ell\rfloor$ is even};\\
\frac{1}{4}(2k_0-\ell), & \text{if\/ $\lfloor k/\ell\rfloor$ is odd.}
\end{cases}
\]

\item Suppose that $(\bfG_k,\bfG')=(\Sp_k,\rmO^-_{\rm even})$.
Then
\begin{multline*}
\underline\deg_q(\Sp_k)_{1,\ell^*}=\frac{1}{4}(k-k_0)(k-\ell+k_0+1) \\
+\begin{cases}
0, & \text{if\/ $\lfloor k/\ell\rfloor$ even};\\
\frac{1}{4}(2k_0-\ell), & \text{if\/ $\lfloor k/\ell\rfloor$ odd, $k_0\neq 0$;}\\
\frac{1}{4}(2k_0-\ell)+(\ell-1), & \text{if\/ $\lfloor k/\ell\rfloor$ odd, $k_0=0$.}
\end{cases}
\end{multline*}
\end{enumerate}
\end{lem}
\begin{proof}
By Corollary~\ref{0323}, we just need to compute $\deg_q(\Lambda_k)$.
First consider the dual pair $(\bfG_k,\bfG')=(\Sp_k,\rmO^+_{\rm even})$.

\begin{enumerate}
\item Suppose that $\lfloor k/\ell\rfloor$ is even.
Then $k-k_0=2\ell\lfloor k/2\ell\rfloor$, and from the construction of $\Lambda_k$ in
Subsection~\ref{0325}, we have
\begin{align*}
\deg_q(\Lambda_k)
&= \sum_{i=1}^{\lfloor k/2\ell\rfloor}\frac{1}{2}\ell(2(k-2i\ell)+\ell+1)+\deg_q(\Lambda_{k_0}) \\
&= \frac{1}{2}\ell\lfloor k/2\ell\rfloor(2k-2\ell\lfloor k/2\ell\rfloor-\ell+1) \\
&= \frac{1}{4}(k-k_0)(k-\ell+k_0+1).
\end{align*}

\item Suppose that $\lfloor k/\ell\rfloor$ is odd.
Then $k-k_0=\ell(2\lfloor k/2\ell\rfloor+1)$ and
\begin{align*}
\deg_q(\Lambda_k)
&= \sum_{i=1}^{\lfloor k/2\ell\rfloor}\frac{1}{2}\ell(2(k-2i\ell)+\ell+1)
+\frac{1}{2}(k-2\ell\lfloor k/2\ell\rfloor-\ell)(\ell+1)+\deg_q(\Lambda_{k_0}) \\
&= \frac{1}{2}\ell\lfloor k/2\ell\rfloor(2k-2\ell\lfloor k/2\ell\rfloor-\ell+1)
+\frac{1}{2}(k-2\ell\lfloor k/2\ell\rfloor-\ell)(\ell+1) \\
&= \frac{1}{4}(k-\ell-k_0)(k+k_0+1)+\frac{1}{2}k_0(\ell+1) \\
&= \frac{1}{4}(k-k_0)(k-\ell+k_0+1)+\frac{1}{4}(2k_0-\ell).
\end{align*}
\end{enumerate}

Consider the dual pair $(\bfG_k,\bfG')=(\Sp_k,\rmO^-_{\rm even})$.

\begin{enumerate}
\item[(3)] Suppose that $\lfloor k/\ell\rfloor$ is even.
Then as the previous case, we have
\begin{align*}
\deg_q(\Lambda_k)
&= \frac{1}{4}(k-k_0)(k-\ell+k_0+1).
\end{align*}

\item[(4)] Suppose that $\lfloor k/\ell\rfloor$ is odd.
Then
\begin{align*}
\deg_q(\Lambda_k)
&= \sum_{i=1}^{\lfloor k/2\ell\rfloor}\frac{1}{2}\ell(2(k-2i\ell)+\ell+1)
+\frac{1}{2}(k-2\ell\lfloor k/2\ell\rfloor-\ell)(\ell+1)+\deg_q(\Lambda_{k_0}) \\
&=\frac{1}{2}\ell\lfloor k/2\ell\rfloor(2k-2\ell\lfloor k/2\ell\rfloor-\ell+1)
+\frac{1}{2}(k-2\ell\lfloor k/2\ell\rfloor-\ell)(\ell+1) \\
&= \frac{1}{4}(k-k_0)(k-\ell+k_0+1)/4+(2k_0-\ell)
+\begin{cases}
0, & \text{if $k_0\neq 0$};\\
\ell-1, & \text{if $k_0=0$}.
\end{cases}
\end{align*}
\end{enumerate}
\end{proof}

\begin{lem}\label{0319}
Let $k,\ell$ be non-negative even integers.
Suppose that $k\equiv k_0\pmod{\ell+1}$ and $0\leq k_0<\ell+1$.
Then, for $\epsilon\in\{+,-\}$,
\[
\underline\deg_q(\rmO^\epsilon_k)_{1,\ell^*}=\frac{1}{4}(k-k_0)(k-\ell+k_0-2)+\begin{cases}
0, & \text{if\/ $\lfloor k/(\ell+1)\rfloor$ is even};\\
-\frac{1}{4}(\ell+1), & \text{if\/ $\lfloor k/(\ell+1)\rfloor$ is odd.}
\end{cases}
\]
\end{lem}
\begin{proof}
As in the proof of Lemma~\ref{0318}, we need to compute $\deg_q(\Lambda_k)$.
First, consider the dual pair  $(\bfG_k,\bfG')=(\rmO^+_k,\Sp)$.

\begin{enumerate}
\item Suppose that $\lfloor k/(\ell+1)\rfloor$ is even.
Then $k-k_0=(2\ell+2)\lfloor k/(2\ell+2)\rfloor$ and from the construction of $\Lambda_k$
in Subsection~\ref{0324}, we have
\begin{align*}
\deg_q(\Lambda_k) 
&= \sum_{i=1}^{\lfloor k/(2\ell+2)\rfloor}\frac{1}{2}(\ell+1)(2k-4i(\ell+1)+\ell) \\
&= \frac{1}{2}(\ell+1)\lfloor k/(2\ell+2)\rfloor(2k-(2\ell+2)\lfloor k/(2\ell+2)\rfloor-\ell-2) \\
&= \frac{1}{4}(k-k_0)(k-\ell+k_0-2).
\end{align*}

\item Suppose that $\lfloor k/(\ell+1)\rfloor$ is odd.
Then $k-k_0=(\ell+1)(2\lfloor k/(2\ell+2)\rfloor+1)$ and
\begin{align*}
&\deg_q(\Lambda_k) \\
&= \sum_{i=1}^{\lfloor k/(2\ell+2)\rfloor}\frac{1}{2}(\ell+1)(2k-4i(\ell+1)+\ell)
 +\frac{1}{2}(k-(2\ell+2)\lfloor k/(2\ell+2)\rfloor-\ell-2)(\ell+1) \\
&= \frac{1}{4}(k-\ell-k_0-1)(k+k_0-1)+\frac{1}{2}(k_0-1)(\ell+1) \\
&= \frac{1}{4}(k-k_0)(k-\ell+k_0-2)-\frac{1}{4}(\ell+1).
\end{align*}
\end{enumerate}

Consider the dual pair  $(\bfG_k,\bfG')=(\rmO^-_k,\Sp)$.

\begin{enumerate}
\item[(3)] If $\lfloor k/(\ell+1\rfloor$ is even,
then $k-k_0=(2\ell+2)\lfloor k/(2\ell+2)\rfloor$, and $\deg_q(\Lambda_k)$ is the same as in (1).

\item[(4)] If $\lfloor k/(\ell+1)\rfloor$ is odd,
then $k-k_0=(\ell+1)(2\lfloor k/(2\ell+2)\rfloor+1)$, and $\deg_q(\Lambda_k)$ is the same as in (2).
\end{enumerate}
\end{proof}

\subsection{Minimal $\ell_*$-admissible symbols}

\begin{lem}
Let $\Lambda\in\cals_{\bfG'}$ be $\ell_*$-admissible.
Then there exists an $\ell_*$-admissible $\Lambda'\in\cals_{\bfG'}$
such that $\deg_q(\rho_{\Lambda'})=\deg_q(\rho_\Lambda)$ and
${\rm def}(\Lambda')=1$ (resp.\ $0,-2$) when $\bfG'=\Sp$ (resp.\ $\rmO^+_{\rm even},\rmO^-_{\rm even}$).
\end{lem}
\begin{proof}
The proof is the same as that of Lemma~\ref{0510}.
\end{proof}

\subsubsection{}\label{0326}
Consider the dual pair $(\bfG,\bfG_n')=(\Sp,\rmO^+_n)$.
Let $\Lambda'_n$ be an $\ell_*$-admissible symbol of defect $0$ and rank $n/2$ defined
recursively as follows.
Note that we will keep $\mu_1\leq \ell/2$ and $\nu_1\leq \ell/2$
from Subsection~\ref{0305}.

\begin{itemize}
\item If $0\leq n<\ell$, let $\Upsilon(\Lambda'_n)=\sqbinom{n/2}{-}$, i.e.,
$\Lambda'_n=\binom{n/2}{0}$;
clearly, $\deg_q(\Lambda'_n)=0$

\item If $\ell\leq n<2\ell$, let $\Upsilon(\Lambda'_n)=\sqbinom{\ell/2}{(n-\ell)/2}$,
i.e., $\Lambda'_n=\binom{\ell/2}{(n-\ell)/2}$.
Now $\binom{(n-\ell)/2}{-}\in\cals_{\Sp_{n-\ell}}$ and is $\ell_*$-admissible,
then by (\ref{0405}), we have $\deg_q(\Lambda'_n)=(n-\ell)(\ell-1)/2$.

\item If $2\ell\leq n$, let
$\Upsilon(\Lambda'_n)=\sqbinom{\ell/2}{\ell/2}\cup\Upsilon(\Lambda'_{n-2\ell})$.
Then
\begin{align*}
\deg_q(\Lambda'_n)
&= \frac{1}{2}(n-\ell)(\ell-1)+\frac{1}{2}(n-2\ell)(\ell+1)+\deg_q(\Lambda'_{n-2\ell}) \\
&= \frac{1}{2}\ell(2(n-2\ell)+\ell-1)+\deg_q(\Lambda'_{n-2\ell}).
\end{align*}
\end{itemize}

\subsubsection{}
Consider the dual pair $(\bfG,\bfG_n')=(\Sp,\rmO^-_n)$.
Let $\Lambda'_n$ be an $\ell_*$-admissible symbol of defect $-2$ and rank $n/2$ defined
recursively as follows.
Note that we will keep $\mu_1\leq \ell/2+1$ and $\nu_1\leq \ell/2-1$
from Subsection~\ref{0305}.

\begin{itemize}
\item If $2\leq n<\ell$, let $\Upsilon(\Lambda'_n)=\sqbinom{-}{n/2-1}$, i.e.,
$\Lambda'_n=\binom{-}{n/2,0}$.
Clearly, $\Lambda'_n$ is $\ell_*$-admissible and $\deg_q(\Lambda'_n)=0$.

\item If $\ell\leq n<2\ell$,
then we define $\Lambda'_n=\binom{-}{\ell/2,(n-\ell)/2}$.
Now $\binom{(n-\ell)/2}{-}\in\cals_{\Sp_{n-\ell}}$
and $\deg_q\binom{(k-\ell)/2}{-}=0$.
Then by (\ref{0405}), we have $\deg_q(\Lambda'_n)=(n-\ell)(\ell-1)/2$.

\item If $2\ell=n$, then we define $\Lambda'_n=\binom{1}{\ell/2+1,\ell/2,0}$.
Now $\binom{\ell/2,0}{1}\in\cals_{\Sp_{n-\ell}}$ and $\binom{1}{0}\in\cals_{\rmO^+_2}$,
and so
$\deg_q(\Lambda'_n)=(n-\ell)(\ell-1)/2+(\ell-1)$.

\item
If $2\ell+2\leq n$, then clearly $\Lambda_n$ satisfies the recursive relation,
\[
\Upsilon(\Lambda'_n)=\textstyle\sqbinom{\ell/2+1}{\ell/2-1}\cup\Upsilon(\Lambda'_{n-2\ell}).
\]
Then
\begin{align*}
\deg_q(\Lambda'_n)
&= \frac{1}{2}(n-\ell)(\ell-1)+\frac{1}{2}(n-2\ell)(\ell+1)+\deg_q(\Lambda'_{n-2\ell}).
\end{align*}
\end{itemize}

\subsubsection{}\label{0322}
Consider the dual pair $(\bfG,\bfG_n')=(\rmO^\epsilon_{\rm even},\Sp_n)$.
Let $\Lambda'_n$ be an $\ell_*$-admissible symbol of defect $1$ and rank $n/2$ defined
recursively as follows.
Note that we need $\mu_1\leq \ell/2$ and $\nu_1\leq \ell/2+1$
from Subsection~\ref{0305}.

\begin{itemize}
\item If $0\leq n<\ell$, let $\Upsilon(\Lambda'_n)=\sqbinom{n/2}{-}$, i.e.,
$\Lambda'_n=\binom{n/2}{-}$.
Clearly, $\Lambda'_n$ is $\ell_*$-admissible and $\deg_q(\Lambda'_n)=0$.

\item If $\ell\leq n<2\ell+2$,
then we define $\Lambda'_n=\binom{\ell/2+1,0}{(n-\ell)/2}$.
Now $\binom{(n-\ell)/2}{0}\in\cals_{\rmO^+_{n-\ell}}$
and $\deg_q\binom{(n-\ell)/2}{0}=0$.
Then by (\ref{0405}), we have $\deg_q(\Lambda'_n)=(n-\ell)(\ell+1)/2$.

\item
If $2\ell+2\leq n$, then clearly $\Lambda'_n$ satisfies the recursive relation,
\[
\Upsilon(\Lambda'_n)=\textstyle\sqbinom{\ell/2}{\ell/2+1}\cup\Upsilon(\Lambda'_{n-2\ell-2}).
\]
Then
\begin{align*}
\deg_q(\Lambda'_n)
&= \frac{1}{2}(n-\ell)(\ell+1)+\frac{1}{2}(n-2\ell-2)(\ell+1)+\deg_q(\Lambda'_{n-2\ell-2}) \\
&= \frac{1}{2}(\ell+1)(2n-3\ell-2)+\deg_q(\Lambda'_{n-2\ell-2}).
\end{align*}
\end{itemize}

\begin{cor}\label{0320}
Let $\ell$ be a positive even integer if\/ $\bfG'_n=\Sp_n$;
a non-negative even integer if\/ $\bfG'_n=\rmO^\epsilon_n$ where $\epsilon\in\{+,-\}$.
Then $\underline\deg_q(\bfG'_n)_{1,\ell_*}=\deg_q(\Lambda'_n)$.
\end{cor}
\begin{proof}
The proof is similar to that of Corollary~\ref{0323}.
\end{proof}

\subsection{Degree bound of $\ell_*$-admissible unipotent characters}

\begin{lem}\label{0511}
Let $n$ be a non-negative even integer, and let $\ell$ be a positive even integer.
Suppose that $n\equiv n_0\pmod\ell$ and $0\leq n_0<\ell$.
Then
\[
\underline\deg_q(\rmO^+_n)_{1,\ell_*}=\frac{1}{4}(n-n_0)(n-\ell+n_0-1)+\begin{cases}
0, & \text{if\/ $\lfloor n/\ell\rfloor$ is even};\\
\tfrac{1}{4}(\ell-2n_0), & \text{if\/ $\lfloor n/\ell\rfloor$ is odd.}
\end{cases}
\]
\end{lem}
\begin{proof}
By Lemma~\ref{0320} we just need to compute $\deg_q(\Lambda'_n)$
where $\Lambda'_n$ is construct in Subsection~\ref{0326}.
Suppose that $\lfloor n/\ell\rfloor$ is even.
Then $n-n_0=2\ell\lfloor n/2\ell\rfloor$ and
\begin{align*}
\deg_q(\Lambda'_n)
&= \sum_{i=1}^{\lfloor n/2\ell\rfloor}\frac{1}{2}\ell(2(n-2i\ell)+\ell-1)+\deg_q(\Lambda'_{n_0}) \\
&= \frac{1}{2}\ell\lfloor n/2\ell\rfloor(2n-2\ell\lfloor n/2\ell\rfloor-\ell-1) \\
&= \frac{1}{4}(n-n_0)(n-\ell+n_0-1).
\end{align*}
Suppose that $\lfloor n/\ell\rfloor$ is odd.
Then $n-n_0=\ell(2\lfloor n/2\ell\rfloor+1)$ and
\begin{align*}
\deg_q(\Lambda'_n)
&= \sum_{i=1}^{\lfloor n/2\ell\rfloor}\frac{1}{2}\ell(2(n-2i\ell)+\ell-1)
+\frac{1}{2}(n-2\ell\lfloor n/2\ell\rfloor-\ell)(\ell-1)+\deg_q(\Lambda'_{n_0}) \\
&=\frac{1}{2}\ell\lfloor n/2\ell\rfloor(2n-2\ell\lfloor n/2\ell\rfloor-\ell-1)
+\frac{1}{2}(n-2\ell\lfloor n/2\ell\rfloor-\ell)(\ell-1) \\
&= \frac{1}{4}(n-\ell-n_0)(n+n_0-1)+\frac{1}{2}n_0(\ell-1) \\
&= \frac{1}{4}(n-n_0)(n-\ell+n_0-1)+\frac{1}{4}(\ell-2n_0).
\end{align*}
\end{proof}

\begin{lem}\label{0512}
Let $n,\ell$ be positive even integers.
Suppose that $n\equiv n_0\pmod\ell$ and $0\leq n_0<\ell$.
Then
\[
\underline\deg_q(\rmO^-_n)_{1,\ell_*}=\frac{1}{4}(n-n_0)(n-\ell+n_0-1)+\begin{cases}
0, & \text{if\/ $\lfloor n/\ell\rfloor$ is even and $n_0\neq 0$};\\
(\ell-1), & \text{if\/ $\lfloor n/\ell\rfloor$ is even and $n_0=0$};\\
\tfrac{1}{4}(\ell-2n_0), & \text{if\/ $\lfloor n/\ell\rfloor$ is odd.}
\end{cases}
\]
\end{lem}
\begin{proof}
By Lemma~\ref{0320} we just need to compute $\deg_q(\Lambda'_n)$
where $\Lambda'_n$ is construct in the previous subsection.
If $\lfloor n/\ell\rfloor$ is even,
then $n-n_0=2\ell\lfloor n/2\ell\rfloor$ and
\begin{align*}
\deg_q(\Lambda'_n)
&=\frac{1}{4}(n-n_0)(n-\ell+n_0-1)+\begin{cases}
0, & \text{if $n_0\neq 0$};\\
\ell-1, & \text{if $n_0=0$}.
\end{cases}
\end{align*}
If $\lfloor n/\ell\rfloor$ is odd,
then $n-n_0=\ell(2\lfloor k/2\ell\rfloor+1)$ and
\begin{align*}
\deg_q(\Lambda'_n)
&= \frac{1}{4}(n-\ell-n_0)(n+n_0-1)+\frac{1}{2}n_0(\ell-1) \\
&= \frac{1}{4}(n-n_0)(n-\ell+n_0-1)+\frac{1}{4}(\ell-2n_0).
\end{align*}
\end{proof}

\begin{lem}\label{0321}
Let $n,\ell$ be non-negative even integers.
Suppose that $n\equiv n_0\pmod{\ell+1}$ and $0\leq n_0<\ell+1$.
Then
\[
\underline\deg_q(\Sp_n)_{1,\ell_*}=\frac{1}{4}(n-n_0)(n-\ell+n_0)+\begin{cases}
0, & \text{if\/ $\lfloor n/(\ell+1)\rfloor$ is even};\\
\frac{1}{4}(\ell+1), & \text{if\/ $\lfloor n/(\ell+1)\rfloor$ is odd.}
\end{cases}
\]
\end{lem}
\begin{proof}
By Lemma~\ref{0320} we just need to compute $\deg_q(\Lambda'_n)$
where $\Lambda'_n$ is construct in the previous subsection.
Let $n\equiv n_0\pmod{\ell+1}$ where $0\leq n_0<\ell+1$.
Then $(\ell+1)\lfloor n/(\ell+1)\rfloor=n-n_0$.
If $\lfloor n/(\ell+1)\rfloor$ is even,
then $n-n_0=(2\ell+2)\lfloor n/(2\ell+2)\rfloor$ and
\begin{align*}
\deg_q(\Lambda'_n)
&=\sum_{i=1}^{\lfloor n/(2\ell+2)\rfloor}\frac{1}{2}(\ell+1)(2n-4i(\ell+1)+\ell+2)
=\frac{1}{4}(n-n_0)(n-\ell+n_0).
\end{align*}
If $\lfloor n/(\ell+1)\rfloor$ is odd,
then $n-n_0=(\ell+1)(2\lfloor n/(2\ell+2)\rfloor+1)$ and
\begin{align*}
& \deg_q(\Lambda'_n) \\
&= \sum_{i=1}^{\lfloor n/(2\ell+2)\rfloor}\frac{1}{2}(\ell+1)(2n-4i(\ell+1)+\ell+2)
+\frac{1}{2}(n-(2\ell+2)\lfloor n/(2\ell+2)\rfloor-\ell)(\ell+1) \\
&= \frac{1}{4}(n-n_0)(n-\ell+n_0)+\frac{1}{4}(\ell+1).
\end{align*}
\end{proof}

\section{Degree Bounds of Irreducible Unipotent Representations}

\subsection{Degree bounds of unipotent representations of even orthogonal groups}
For a classical group $\bfG_n$ and an integer $k\leq n$, we define
\begin{align}
\begin{split}
\overline\deg_q(\bfG_n)_1^k
&= \max\{\,\deg_q(\rho)\mid\rho\in\cale(\bfG_n(q),(1)),\ \Theta\text{\rm -rk}(\rho)=k\,\}; \\
\underline\deg_q(\bfG_n)_1^k
&= \min\{\,\deg_q(\rho)\mid\rho\in\cale(\bfG_n(q),(1)),\ \Theta\text{\rm -rk}(\rho)=k\,\}.
\end{split}
\end{align}
Now we have the bounds of degrees in $q$ of unipotent representations.

\begin{prop}\label{0313}
Let $k,n$ be even and $0\leq k<n$.
Suppose that $k\equiv k_0\pmod{n-k}$ and $0\leq k_0<n-k$.
Then
\begin{align*}
\overline\deg_q(\rmO^\epsilon_n)^k_1
&= \frac{1}{4}k(2n-k-2), \\
\underline\deg_q(\rmO^\epsilon_n)^k_1
&=\frac{1}{4}(n-k_0)(k+k_0-1) \\
&\qquad\qquad\qquad + \begin{cases}
\tfrac{1}{4}(n-k-2k_0), & \text{if\/ $\lfloor k/(n-k)\rfloor$ even;} \\
0, & \text{if\/ $\lfloor k/(n-k)\rfloor$ odd, $\epsilon=+$;} \\
0, & \text{if\/ $\lfloor k/(n-k)\rfloor$ odd, $\epsilon=-$, $k_0\neq 0$;} \\
n-k-1, & \text{if\/ $\lfloor k/(n-k)\rfloor$ odd, $\epsilon=-$, $k_0=0$.}
\end{cases}
\end{align*}
\end{prop}
\begin{proof}
Let $\rho'$ be an irreducible unipotent representation of $G'_n$ of $\Theta$-rank $k$.
Then there exist a linear character $\chi'$ of $G'_n$,
a dual pair $(\bfG_k,\bfG'_n)$ and an irreducible $(n-k)$-admissible
unipotent representation $\rho$ of $G_k$ such that $\rho'\chi'=\underline\theta(\rho)$.

Suppose that $\bfG'_n=\rmO^+_n$.
For $k$ even and $0\leq k\leq n-2$,
the symbol $\Lambda=\binom{k,k-1,\ldots,0}{k,k-1,\ldots,1}\in\cals_{\Sp_k}$
with $\Upsilon(\Lambda)=\sqbinom{-}{1,1,\ldots,1}$ is $(n-k)^*$-admissible for the pair $(\Sp_k,\rmO^+_n)$.
Moreover, $\rho_\Lambda$ has maximal degree in $q$ among all unipotent representations
of $\Sp_k(q)$ and $\deg_q(\rho_\Lambda)=k^2/4$.
Hence by (\ref{0405}),
the maximum degree in $q$ of unipotent representations of $\rmO^+_n(q)$ of $\Theta$-rank $k$ is
equal to
\[
\frac{1}{4}k^2+\frac{1}{2}k(n-k-1)
=\frac{1}{4}k(2n-k-2).
\]
Next we consider the minimum value of the degree in $q$.
\begin{enumerate}
\item Suppose that $\lfloor k/(n-k)\rfloor$ is even.
Now by Lemma~\ref{0318} with $\ell=n-k$, the minimum value of $\deg_q(\rho)$ is
$(k-k_0)(2k-n+k_0+1)/4$,
and then by (\ref{0405}) the minimum value of $\deg_q(\rho')$ is
\[
\frac{1}{4}(k-k_0)(2k-n+k_0+1)+\frac{1}{2}k(n-k-1)
= \frac{1}{4}(n-k_0)(k+k_0-1)+\frac{1}{4}(n-k-2k_0).
\]

\item Suppose that $\lfloor k/(n-k)\rfloor$ is odd.
Now by Lemma~\ref{0318} and (\ref{0405}) the minimum value of $\deg_q(\rho')$ is
\begin{multline*}
\frac{1}{4}(k-k_0)(2k-n+k_0+1)+\frac{1}{4}(2k_0-n+k)+\tfrac{1}{2}k(n-k-1)
= \frac{1}{4}(n-k_0)(k+k_0-1).
\end{multline*}
\end{enumerate}

Next suppose that $\bfG'_n=\rmO^-_n$.
For any $0\leq k\leq n-2$,
the symbol $\Lambda=\binom{k,k-1,\ldots,0}{k,k-1,\ldots,1}\in\cals_{\Sp_k}$
with $\Upsilon(\Lambda)=\sqbinom{-}{1,1,\ldots,1}$ is $(n-k)^*$-admissible for the pair $(\Sp_k,\rmO^-_n)$.
Hence the maximum degree in $q$ of unipotent representations of $\rmO^-_n(q)$ of $\Theta$-rank $k$ is
also equal to $k(2n-k-2)/4$.
Next we consider the minimum value of the degree in $q$.
\begin{enumerate}
\item[(3)] Suppose that $\lfloor k/(n-k)\rfloor$ is even.
As in (1), the maximum value of $\deg_q(\rho')$ is
$(n-k_0-1)(k+k_0)/4$.

\item[(4)] Suppose that $\lfloor k/(n-k)\rfloor$ is odd and $k_0\neq 0$.
The situation is the same as in (2).

\item[(5)] Suppose that $\lfloor k/(n-k)\rfloor$ is odd and $k_0=0$.
Now by Lemma~\ref{0318} and (\ref{0405}), the minimum value of $\deg_q(\rho')$ is
\begin{multline*}
\frac{1}{4}(k-k_0)(2k-n+k_0+1)+\frac{1}{4}(2k_0-n+k)+(n-k-1)+\frac{1}{2}k(n-k-1) \\
= \frac{1}{4}(n-k_0)(k+k_0-1)+(n-k-1).
\end{multline*}

\end{enumerate}
\end{proof}

\begin{rem}
Proposition~\ref{0313} can also be proved by using Lemma~\ref{0511} and Lemma~\ref{0512}
with $\ell=n-k$.
Note that now $n_0=k_0$ and $\lfloor n/(n-k)\rfloor$ is even if and only if
$\lfloor k/(n-k)\rfloor$ is odd.
\end{rem}

\begin{cor}
If $n$ is not an even multiple of\/ $(n-k)$,
then $\overline\deg_q(\rmO^+_n)^k_1=\overline\deg_q(\rmO^-_n)^k_1$.
\end{cor}
\begin{proof}
This follows from Proposition~\ref{0313} immediately.
\end{proof}

\begin{exam}
Suppose that $n=8$.
Then $k=0,2,4,6$, and $n$ is an even multiple of $(n-k)$ if $k=4,6$.
Now we have the following table from Proposition~\ref{0313}:
\[
\begin{tabular}{c|cccccc}
\toprule
$k$ & $0$ & $2$ & $4$ & $6$ \\
\midrule
$\underline\deg_q(\rmO^+_8)^k_1$ & $0$ & $5$ & $6$ & $10$ \\
\midrule
$\underline\deg_q(\rmO^-_8)^k_1$ & $0$ & $5$ & $9$ & $11$ \\
\bottomrule
\end{tabular}
\]
Note that $\underline\deg_q(\rmO^-_n)^k_1-\underline\deg_q(\rmO^+_n)^k_1=n-k-1$
if $n$ is an even multiple of $(n-k)$.
\end{exam}

\subsection{Degree bounds of unipotent representations of symplectic groups}

\begin{prop}\label{0509}
Let $k,n$ be even and $0\leq k\leq n$.
Suppose that $k\equiv k_0\pmod{n-k+1}$ and $0\leq k_0<n-k+1$.
Then
\begin{align*}
\overline\deg_q(\Sp_n)^k_1
&= \frac{1}{4}k(2n-k) \\
\underline\deg_q(\Sp_n)^k_1
&= \frac{1}{4}(n-k_0+1)(k+k_0-1)+\begin{cases}
\tfrac{1}{4}(n-k+1), & \text{if\/ $\lfloor k/(n-k+1)\rfloor$ is even;} \\
0, & \text{if\/ $\lfloor k/(n-k+1)\rfloor$ is odd.}
\end{cases}
\end{align*}
\end{prop}
\begin{proof}
Suppose that $\bfG'_n=\Sp_n$.
For $0\leq k\leq n$,
the symbol $\Lambda^+=\binom{k,k-1,\ldots,1}{k-1,k-2,\ldots,0}\in\cals_{\rmO^+_k}$
with $\Upsilon(\Lambda^+)=\sqbinom{1,1,\ldots,1}{-}$ is $(n-k)$-admissible for the dual pair
$(\rmO^+_k,\Sp_n)$.
Moreover, $\rho_{\Lambda^+}$ has maximal degree in $q$ among all unipotent representations
of $\rmO^+_k(q)$ and $\deg_q(\Lambda^+)=k(k-2)/4$.
Similarly, for $0\leq k\leq n$,
the symbol $\Lambda^-=\binom{k-1,k-2,\ldots,1}{k,k-1,\ldots,0}\in\cals_{\rmO^-_k}$
with $\Upsilon(\Lambda^-)=\sqbinom{1,1,\ldots,1}{-}$ is $(n-k)$-admissible for the dual pair
$(\rmO^-_k,\Sp_n)$.
Moreover, $\rho_{\Lambda^-}$ has maximal degree in $q$ among all unipotent representations
of $\rmO^-_k(q)$ and $\deg_q(\Lambda)=k(k-2)/4$.
Hence by (\ref{0405}),
no matter which one of the dual pairs $(\rmO^+_k,\Sp_n)$ or $(\rmO^-_k,\Sp_n)$ we choose,
the maximum degree in $q$ of unipotent representations of $\Sp_n(q)$ of $\Theta$-rank $k$ is
equal to
\[
\frac{1}{4}k(k-2)+\frac{1}{2}k(n-k+1)
=\frac{1}{4}k(2n-k).
\]

Next we consider the minimum value of the degree in $q$.
As in the case for maximum value,
the minimum value of $\deg_q(\rho')$ does not depend on which one
of the dual pairs $(\rmO^+_k,\Sp_n)$ or $(\rmO^-_k,\Sp_n)$ we choose
to produce $\underline\theta(\rho)$.
\begin{enumerate}
\item Suppose that $\lfloor k/(n-k+1)\rfloor$ is even.
Now by Lemma~\ref{0319} with $\ell=n-k$,
the minimum value of $\deg_q(\rho)$ is $(k-k_0)(2k-n+k_0-2)/4$.
So by (\ref{0406}) the minimum value of $\deg_q(\rho')$ is
\begin{multline*}
\frac{1}{4}(k-k_0)(2k-n+k_0-2)+\frac{1}{2}k(n-k+1) \\
= \frac{1}{4}(n-k_0+1)(k+k_0-1)+\frac{1}{4}(n-k+1).
\end{multline*}

\item Suppose that $\lfloor k/(n-k+1)\rfloor$ is odd.
Now by Lemma~\ref{0319} and (\ref{0406}), the minimum value of $\deg_q(\rho')$ is
\begin{multline*}
\frac{1}{4}(k-k_0)(2k-n+k_0-2)-\frac{1}{4}(n-k+1)+\frac{1}{2}k(n-k+1) \\
= \frac{1}{4}(n-k_0+1)(k+k_0-1).
\end{multline*}
\end{enumerate}
\end{proof}

\begin{cor}
For $k=2$, $n$ even and $n\geq 2$, 
we have $\overline\deg_q(\Sp_n)^k_1=\underline\deg_q(\Sp_n)^k_1=n-1$.
\end{cor}
\begin{proof}
First suppose $k=2$ and $n=2$.
Then $\lfloor k/(n-k+1)\rfloor=2$, $k_0=0$, and
\[
\underline\deg_q(\Sp_2)^k_1
=\frac{1}{4}(2+1)(2-1)+\frac{1}{4}
=1
=\overline\deg_q(\Sp_2)^k_1.
\]
Next suppose $k=2$ and $n\geq 4$.
Then $\lfloor k/(n-k+1)\rfloor=0$, $k_0=2$, and
\[
\underline\deg_q(\Sp_n)^k_1
=\frac{1}{4}(n-2+1)(2+2-1)+\frac{1}{4}(n-2+1)
=n-1
=\overline\deg_q(\Sp_n)^k_1.
\]
\end{proof}

\begin{rem}
Proposition~\ref{0509} can also be proved by using Lemma~\ref{0321} with $\ell=n-k$.
Note that if $k_0\geq 1$, then $n_0=k_0-1$, and $\lfloor n/(n-k+1)\rfloor$ is even if and only if
$\lfloor k/(n-k+1)\rfloor$ is odd.
If $k_0=0$, then $n_0=n-k$, and $\lfloor n/(n-k+1)\rfloor$ and $\lfloor k/(n-k+1)\rfloor$
are both even or both odd.
\end{rem}

\begin{exam}
Consider the group $\Sp_{12}$, i.e., $n=12$.
For $k$ even and $0\leq k\leq n$, let $\ell=n-k$ and
$\Lambda^k$ the symbol $\Lambda'_n$ construct in Subsection~\ref{0322}.
Note that $k_0\equiv k\pmod {n-k+1}$ and $0\leq k_0 <n-k+1$.
Now we have the following table from Proposition~\ref{0509}:
\[
\begin{tabular}{c|cccccccc}
\toprule
$k$ & $0$ & $2$ & $4$ & $6$ & $8$ & $10$ & $12$ \\
$k_0$ & $0$ & $2$ & $4$ & $6$ & $3$ & $1$ & $0$ \\
\midrule
$\Lambda^k$ & $\binom{6}{-}$ & $\binom{6,0}{1}$ & $\binom{5,0}{2}$ & $\binom{4,0}{3}$ &
$\binom{3,1}{3}$ & $\binom{3,2,0}{3,2}$ & $\binom{6,5,4,3,2,1,0}{6,5,4,3,2,1}$ \\
$\Upsilon(\Lambda^k)$ & $\sqbinom{6}{0}$ & $\sqbinom{5}{1}$ & $\sqbinom{4}{2}$ &
$\sqbinom{3}{3}$ & $\sqbinom{2,1}{3}$ & $\sqbinom{1,1}{2,2}$ & $\sqbinom{0}{1,1,1,1,1,1}$ \\
\midrule
$\overline\deg_q(\Sp_{12})_1^k$ & $0$ & $11$ & $20$ & $27$ & $32$ & $35$ & $36$ \\
$\underline\deg_q(\Sp_{12})_1^k$ & $0$ & $11$ & $18$ & $21$ & $25$ & $30$ & $36$ \\
\bottomrule
\end{tabular}
\]
\end{exam}

\begin{exam}\label{0415}
The minimum value of the degrees in $q$ for unipotent representations of maximal $\Theta$-rank is as follows.
\begin{enumerate}
\item If $\bfG=\Sp_n$ and $k=n$,
then $\lfloor n/(n-k+1)\rfloor$ is even and $k_0=0$.
Hence $\underline\deg_q(\Sp_n)^n_1=n^2/4$, which is equal to the maximum value.
This is obvious because $\Sp_n(q)$ has only one unipotent character of $\Theta$-rank $n$,
namely, the Steinberg character.

\item If $\bfG=\rmO^+_n$ and $k=n-2$,
then $k_0=0$.
Therefore by Proposition~\ref{0313},
\[
\underline\deg_q(\rmO^+_n)_1^{n-2}=\begin{cases}
\tfrac{1}{4}n(n-3), & \text{if $n\equiv 0\pmod{4}$};\\
\tfrac{1}{4}(n-1)(n-2), & \text{if $n\equiv 2\pmod{4}$.}
\end{cases}
\]

\item If $\bfG=\rmO^-_n$ and $k=n-2$,
then $k_0=0$.
Therefore by Proposition~\ref{0313},
\[
\underline\deg_q(\rmO^-_n)_1^{n-2}=\begin{cases}
\tfrac{1}{4}n(n-3)+1, & \text{if $n\equiv 0\pmod{4}$};\\
\tfrac{1}{4}(n-1)(n-2), & \text{if $n\equiv 2\pmod{4}$.}
\end{cases}
\]
\end{enumerate}
\end{exam}

\section{Jordan Decomposition for Representations}

\subsection{Jordan decomposition for symplectic groups or orthogonal groups}
Recall that for a rational maximal torus $T^*$ containing $s$,
the Deligne-Lusztig virtual character $R^\bfG_{\bfT^*,s}$ is defined.

\begin{prop}[Lusztig]
There is a bijection $\grL_s\colon\cale(G,(s))\rightarrow\cale(C_{G^*}(s),(1))$
such that $R^\bfG_{\bfT^*,s}\mapsto \varepsilon_\bfG\varepsilon_{C_{\bfG^*}(s)}R^{C_{\bfG^*}(s)}_{\bfT^*,1}$
where $C_{\bfG^*}(s)$ denotes the centralizer in $\bfG^*$ of $s$,
$\varepsilon_\bfG=(-1)^\kappa$ and $\kappa$ is the relative rank of\/ $\bfG$.
Moreover, for $\rho\in\cale(G,(s))$ we have
\begin{equation}\label{0203}
\rho(1)=\frac{|G|_{p'}}{|C_{G^*}(s)|_{p'}}\grL_s(\rho)(1)
\end{equation}
where $|G|_{p'}$ denotes greatest factor of\/ $|G|$ not divided by $p$,
$\epsilon_\bfG=(-1)^{r}$ where $r$ is the $\bfF_q$-rank of\/ $\bfG$.
\end{prop}
The bijection $\grL_s$ is called a \emph{Jordan decomposition} of representations.
For $s\in (G^*)^0$, we define $\bfG^{(0)}$, $\bfG^{(-)}$, $\bfG^{(+)}$ so that there is a bijection
\[
\cale(C_{G^*}(s),(1))\rightarrow\cale(G^{(0)}\times G^{(-)}\times G^{(+)},(1)).
\]
Moreover, we known that
\[
|C_{G^*}(s)|_{p'}=|G^{(0)}|_{p'}\cdot|G^{(-)}|_{p'}\cdot|G^{(+)}|_{p'}.
\]
It is known that $\bfG^{(0)}$ is a product of unitary groups or general linear groups,
and $\bfG^{(-)},\bfG^{(+)}$ are given as follows:
\[
(\bfG^{(-)},\bfG^{(+)})=\begin{cases}
(\rmO^{\epsilon'}_{n^{(-)}},\rmO^{\epsilon'\epsilon}_{n^{(+)}}),
& \text{if $\bfG=\rmO^\epsilon_n$ and $n$ even};\\
(\rmO^{\epsilon'}_{n^{(-)}},\Sp_{n^{(+)}}),
& \text{if $\bfG=\Sp_n$};\\
(\Sp_{n^{(-)}},\Sp_{n^{(+)}}),
& \text{if $\bfG=\SO_n$ and $n$ odd}
\end{cases}
\]
for some $\epsilon'\in\{+,-\}$ where $n^{(-)}$ (resp.~$n^{(+)}$) denotes the multiplicity
of $-1$ (resp.~$+1$) in the set of ``eigenvalues'' of $s$.
So now a Jordan decomposition $\grL_s$ induces a bijective mapping
\[
\Xi_s\colon \cale(G,(s))\rightarrow \cale(G^{(0)}(s)\times G^{(-)}(s)\times G^{(+)}(s),(1)).
\]
We can write $\Xi_s(\rho)=\rho^{(0)}\otimes\rho^{(-)}\otimes\rho^{(+)}$.

\subsection{General $\ell^*$-admissible and $\ell_*$-admissible representations}\label{0413}
Now let $\ell$ be a non-negative integer and let $\bfG_k=\SO_k$, $\rmO^\epsilon_k$ or $\Sp_k$.
For an irreducible representation $\rho\in\cale(G_k,(s))$ for some semisimple $s$,
we write $\Xi_s(\rho)=\rho^{(0)}\otimes\rho_{\Lambda^{(-)}}\otimes\rho_{\Lambda^{(+)}}$.
Then an irreducible character $\rho$ of $G_k$ is called \emph{$\ell^*$-admissible}
if the following conditions are satisfied:
\begin{enumerate}
\item[(I)] $\bfG_k=\rmO^\epsilon_k$ or $\Sp_k$ where $k$ is even, $\ell$ is even,
and $\rho_{\Lambda^{(-)}}$ is $\ell_*$-admissible, $\rho_{\Lambda^{(+)}}$ is $\ell^*$-admissible;

\item[(II)] $\bfG_k=\Sp_k$ where $k$ is even, $\ell$ is odd,
and $\rho_{\Lambda^{(-)}}$ is $(\ell-1)^*$-admissible, $\rho_{\Lambda^{(+)}}$ is $(\ell-1)_*$-admissible;

\item[(III)] $\bfG_k=\SO_k$ where $k$ is odd, $\ell$ is odd,
$\rho_{\Lambda^{(-)}}$ is $(\ell+1)^*$-admissible and $\rho_{\Lambda^{(+)}}$ is $(\ell-1)^*$-admissible.
\end{enumerate}
Note that the case when $\bfG_k=\SO_k$, $\rmO^\epsilon_k$ and $k+\ell$ is odd is undefined.

Let $\bfG_n'=\SO_n$, $\rmO^\epsilon_n$ or $\Sp_n$.
For an irreducible representation $\rho'\in\cale(G_n',(s'))$ for some semisimple $s'$,
we write $\Xi_{s'}(\rho')=\rho'^{(0)}\otimes\rho_{\Lambda'^{(-)}}\otimes\rho_{\Lambda'^{(+)}}$.
Then an irreducible character $\rho'$ of $G_n'$ is called \emph{$\ell_*$-admissible}
if one of the following conditions is satisfied:
\begin{enumerate}
\item[(IV)] $\bfG'_n=\rmO^\epsilon_n$ or $\Sp_n$ where $n$ is even, $\ell$ is even,
and both $\rho_{\Lambda^{(-)}},\rho_{\Lambda^{(+)}}$ are $\ell_*$-admissible;

\item[(V)] $\bfG'_n=\Sp_n$ where $n$ is even, $\ell$ is odd,
and $\rho_{\Lambda^{(-)}}$ is $(\ell+1)_*$-admissible, $\rho_{\Lambda^{(+)}}$ is $(\ell-1)_*$-admissible;

\item[(VI)] $\bfG'_n=\SO_n$ where $n$ is odd, $\ell$ is odd,
both $\rho_{\Lambda^{(-)}},\rho_{\Lambda^{(+)}}$ are $(\ell-1)_*$-admissible.
\end{enumerate}
Note that the case when $\bfG_n'=\SO_n$, $\rmO^\epsilon_n$ and $n-\ell$ is odd is undefined.

The following generalization of Proposition~\ref{0407} can be found in \cite{pan-theta-rank}:

\begin{prop}
Consider the dual pair $(\bfG_k,\bfG_n')=(\rmO^\epsilon_k,\Sp_n)$ or $(\Sp_k,\rmO^\epsilon_n)$ where $k\leq n$.
\begin{enumerate}
\item[(i)] If $\rho'\in\Irr(G_n')$ is $(n-k)_*$-admissible,
then $\Theta\text{\rm -rk}(\rho')\geq k$.

\item[(ii)] If $\rho\in\Irr(G_k)$ is $(n-k)^*$-admissible,
then $\underline\theta(\rho)$ is defined and of\/ $\Theta$-rank $k$.

\item[(iii)] An irreducible representation $\rho'$ of\/ $\rmO^\epsilon_n(q)$ is of\/ $\Theta$-rank $k$ if and only if
there is a linear character $\chi'$ of\/ $\rmO^\epsilon_n(q)$ such that
$\rho'\chi'=\underline\theta(\rho)$ for some $(n-k)^*$-admissible representation $\rho\in\Irr(\Sp_k(q))$.
Moreover,
\begin{equation}
\deg_q(\rho')=\deg_q(\rho)+\frac{1}{2}k(n-k-1).
\end{equation}

\item[(iv)] An irreducible representation $\rho'$ of\/ $\Sp_n(q)$ is of\/ $\Theta$-rank $k$ if and only if
$\rho'=\underline\theta(\rho)$ for some $(n-k)^*$-admissible representation $\rho\in\Irr(\rmO^\epsilon_k(q))$
for some $\epsilon\in\{+,-\}$.
Moreover,
\begin{equation}
\deg_q(\rho')=\deg_q(\rho)+\frac{1}{2}k(n-k+1).
\end{equation}
\end{enumerate}
\end{prop}

\subsection{Degree bounds of unipotent representations of an odd orthogonal group}
\begin{prop}
Let $k$ be even, $n$ be odd, and $0\leq k<n$.
Suppose that $k\equiv k_0\pmod{n-k}$ and $0\leq k_0<n-k$.
Then
\begin{align*}
\overline\deg_q(\SO_n)^k_1
&= \frac{1}{4}k(2n-k-2) \\
\underline\deg_q(\SO_n)^k_1
&= \frac{1}{4}(n-k_0)(k+k_0-1)+\begin{cases}
\frac{1}{4}(n-k), & \text{if\/ $\lfloor k/(n-k)\rfloor$ is even;}\\
0, & \text{if\/ $\lfloor k/(n-k)\rfloor$ is odd.}
\end{cases}
\end{align*}
\end{prop}
\begin{proof}
Suppose $k$ is even, $n$ is odd, and $0\leq k<n$.
Let $\rho'$ be a unipotent character of $\SO_n(q)$ of $\Theta$-rank $k$
and write $\Xi_1(\rho')=\rho'^{(0)}\otimes\rho'^{(-)}\otimes\rho'^{(+)}$.
Then both $\rho'^{(0)},\rho'^{(-)}$ are trivial and $\rho'^{(+)}$ is a
unipotent character of $\Sp_{n-1}(q)$ and of $\Theta$-rank $k$.
Note that $\deg_q(\rho')=\deg_q(\rho'^{(+)})$.
The the proposition follows from Proposition~\ref{0509} immediately.
\end{proof}

\subsection{An inequality}

We need a very basic inequality which will be used in the next three sections.
A proof can be found in \cite{pan-degree-unitary} \S 5.3.

\begin{lem}\label{0621}
Let $c,\ell$ be two constant numbers such that $0\leq c<\ell$.
For three numbers $x,y,z$ such that $0\leq x\leq \ell$, $0\leq y\leq \ell$, $0\leq z\leq \ell$,
and either $x+y+z=c$ or $x+y+z=c+\ell$.
Then the function
\[
f(x,y,z)=x(\ell-x)+y(\ell-y)+z(\ell-z)
\]
achieves its minimum value at $(x,y,z)=(c,0,0),(0,c,0)$ or $(0,0,c)$.
\end{lem}

\section{Character Degree Bounds for Even Orthogonal Groups}

\subsection{Lusztig correspondence}\label{0601}
Let $\bfG'=\rmO^\epsilon_n$ where $n$ is even.
Let $\rho'\in\Irr(G')$ such that $\Theta\text{\rm -rk}(\rho')=k$ where $k$ is an even integer
such that $0\leq k\leq n$.
Suppose that $\rho'\in\cale(G',(s'))$ for some semisimple $s'$.
Then
\begin{itemize}
\item $\bfG'^{(0)}$ is a product of unitary groups or general linear groups;

\item $\bfG'^{(-)}=\rmO^{\epsilon^{(-)}}_{n^{(-)}}$ where $n^{(-)}$ is even, $\epsilon^{(-)}=\pm$;

\item $\bfG'^{(+)}=\rmO^{\epsilon^{(+)}}_{n^{(+)}}$ where $n^{(+)}$ is even, $\epsilon^{(-)}=\pm$,
\end{itemize}
and $n=n^{(0)}+n^{(-)}+n^{(+)}$.
Write $\Xi_{s'}(\rho')=\rho'^{(0)}\otimes\rho'^{(-)}\otimes\rho'^{(+)}$.
Now by (\ref{0203}) we have
\begin{equation}\label{0702}
\deg_q(\rho')=\frac{1}{4}n^2+I'^{(0)}+I'^{(-)}+I'^{(+)}
\end{equation}
where
\begin{align}
\begin{split}
I'^{(0)} &=\deg_q(\rho'^{(0)})-\deg_q(|G'^{(0)}|_{p'}), \\
I'^{(-)} &=\deg_q(\rho'^{(-)})-\deg_q(|\rmO_{n^{(-)}}(q)|_{p'})=\deg_q(\rho'^{(-)})-\frac{1}{4}(n^{(-)})^2, \\
I'^{(+)} &=\deg_q(\rho'^{(+)})-\deg_q(|\rmO_{n^{(+)}}(q)|_{p'})=\deg_q(\rho'^{(+)})-\frac{1}{4}(n^{(+)})^2.
\end{split}
\end{align}
In order to ensure $\Theta\text{\rm -rk}(\rho')=k$, we need
\begin{itemize}
\item both $\rho'^{(-)},\rho'^{(+)}$ are $(n-k)_*$-admissible,

\item either $\rho'^{(-)}$ is of $\Theta$-rank $n^{(-)}+(k-n)$ or
$\rho'^{(+)}$ is of $\Theta$-rank $n^{(+)}+(k-n)$.
\end{itemize}
Because $\Theta\text{\rm -rk}(\rho')=\Theta\text{\rm -rk}(\rho'\chi_{\bfG'})$,
$\deg_q(\rho')=\deg_q(\rho'\chi_{\bfG'})$ and
$\Xi_{-s'}(\rho'\chi_{\bfG'})=\rho'^{(0)}\otimes\rho'^{(+)}\otimes\rho'^{(-)}$,
we may assume that $\rho'^{(+)}$ is of $\Theta$-rank $n^{(+)}+(k-n)$.

\subsection{Degree bounds for split even orthogonal groups}
In this subsection, we consider the group $\rmO^+_n$.

\begin{lem}\label{0703}
Suppose that $k,n$ are both even and $0\leq k\leq n$.
Then
\[
\overline\deg_q(\rmO^+_n)^k=\frac{1}{2}k(n-k-1)+\frac{1}{4}k^2.
\]
\end{lem}
\begin{proof}
First we consider the case that $k=n$.
From \cite{pan-theta-rank} corollary 3.14, $\Theta\text{-rk}(\rho')=n$ implies that
$n^{(-)}=n^{(+)}=0$, i.e., $n=n^{(0)}$.
Then $\deg_q(\rho')=n^2/4-n/2$.

Next suppose that $0\leq k<n$.
Now we need $\rho'^{(0)},\rho'^{(-)}$ to be the Steinberg characters of $G'^{(0)},G'^{(-)}$ respectively,
and $\rho'^{(+)}$ to be of $\Theta$-rank $n^{(+)}-(n-k)$.
Then from Proposition~\ref{0313}, we know that
\begin{align*}
I'^{(0)} &=-\frac{1}{2}n^{(0)}, \\
I'^{(-)} &=\frac{1}{4}n^{(-)}(n^{(-)}-2)-\frac{1}{4}(n^{(-)})^2=-\frac{1}{2}n^{(-)}, \\
I'^{(+)} &=\frac{1}{4}(n^{(+)}+k-n)(n^{(+)}+n-k-2)-\frac{1}{4}(n^{(+)})^2=-\frac{1}{2}n^{(+)}-\frac{1}{4}(n-k)(n-k-2).
\end{align*}
Then by (\ref{0702}), we have
\begin{align*}
\deg_q(\rho')
&= \frac{1}{4}n^2-\frac{1}{2}n^{(0)}-\frac{1}{2}n^{(-)}-\frac{1}{2}n^{(+)}-\frac{1}{4}(n-k)(n-k-2) \\
&= \frac{1}{2}k(n-k-1)+\frac{1}{4}k^2.
\end{align*}
Note that $n^{(0)}+n^{(-)}+n^{(+)}=n$.
\end{proof}

\begin{lem}\label{0704}
Suppose that $n$ is even.
Then
\[
\underline\deg_q(\rmO_n^+)^n=\frac{1}{8}n(n-2).
\]
\end{lem}
\begin{proof}
As in the proof of Lemma~\ref{0703}, we must have $n^{(-)}=n^{(+)}=0$, i.e., $n=n^{(0)}$.
To achieve the minimum value of $\deg_q(\rho')$, we take $\bfG^{(0)}=\rmU_{n^{(0)}/2}$
and $\rho'^{(0)}$ to be trivial representation.
Then $I'^{(0)}=0-n(n+2)/8$ and $I'^{(-)}=I'^{(+)}=0$.
Hence $\deg_q(\rho')=n^2/4-n(n+2)/8=n(n-2)/8$.
\end{proof}

\begin{lem}\label{0705}
Suppose that $k,n$ are both even and $0\leq k<n$.
Then
\begin{align*}
\underline\deg_q(\rmO^+_n)^k &=\begin{cases}
\frac{1}{2}k(n-k-1)+\frac{1}{8}k(k+2), & \text{if\/ $2n/3\leq k<n$};\\
\frac{1}{2}(3k-n-1)(n-k), & \text{if\/ $n/2\leq k<2n/3$};\\
\frac{1}{2}k(n-k-1), & \text{if\/ $0\leq k<n/2$}.
\end{cases}
\end{align*}
\end{lem}
\begin{proof}
Keep the notations in Subsection~\ref{0601}.
Because now we want to consider the minimum value of $\deg_q(\rho')$ and
there is not restriction on $\rho'^{(0)}$, we may assume that
$\bfG'^{(0)}=\rmU_{n^{(0)}/2}$ and $\rho'^{(0)}$ is trivial, and then
\[
I'^{(0)}=-\frac{1}{8}n^{(0)}(n^{(0)}+2).
\]
Moreover, from Lemma~\ref{0511}, Lemma~\ref{0512} and Proposition~\ref{0313},
we may assume that $\epsilon^{(-)}=\epsilon^{(+)}=+$.

Recall that we need $\rho'^{(-)}$ to be $(n-k)_*$-admissible.
Let $k^{(-)}=n^{(-)}$ and $k_0^{(-)}\equiv k^{(-)}\pmod{n-k}$ where $0\leq k_0^{(-)}<n-k$.
\begin{itemize}
\item Suppose that $\lfloor k^{(-)}/(n-k)\rfloor$ is even.
Then by Lemma~\ref{0511} with $\ell=n-k$, we have
\begin{align*}
I'^{(-)}
&= \frac{1}{4}(k^{(-)}-k_0^{(-)})(k^{(-)}-n+k+k_0^{(-)}-1)-\frac{1}{4}(k^{(-)})^2 \\
&= -\frac{1}{4}k^{(-)}(n-k+1)+\frac{1}{4}k_0^{(-)}(n-k+1-k_0^{(-)}).
\end{align*}

\item Suppose that $\lfloor k^{(-)}/(n-k)\rfloor$ is odd.
Then we have
\begin{align*}
I'^{(-)}
&= \frac{1}{4}(k^{(-)}-k_0^{(-)}-1)(k^{(-)}-n+k+k_0^{(-)})-\frac{1}{4}(k^{(-)})^2 \\
&= -\frac{1}{4}k^{(-)}(n-k+1)+\frac{1}{4}k_0^{(-)}(n-k-1-k_0^{(-)})+\frac{1}{4}(n-k).
\end{align*}
\end{itemize}

Now we need $\rho'^{(+)}$ to be of $\Theta$-rank $n^{(+)}-(n-k)$.
Let $k^{(+)}=n^{(+)}-(n-k)$ and $k_0^{(+)}\equiv k^{(+)}\pmod{n-k}$ where $0\leq k_0^{(+)}<n-k$.
\begin{itemize}
\item Suppose that $\lfloor k^{(+)}/(n-k)\rfloor$ is even.
Then by Proposition~\ref{0313},
we have
\begin{align*}
I'^{(+)}
&=\frac{1}{4}(n^{(+)}-k_0^{(+)}-1)(k^{(+)}+k_0^{(+)})-\frac{1}{4}(n^{(+)})^2 \\
&= -\frac{1}{4}n^{(+)}(n-k+1)+\frac{1}{4}k_0^{(+)}(n-k-1-k_0^{(+)})+\frac{1}{4}(n-k).
\end{align*}

\item Suppose that $\lfloor k^{(+)}/(n-k)\rfloor$ is odd.
Then by Proposition~\ref{0313},
we have
\begin{align*}
I'^{(+)}
&= \frac{1}{4}(n^{(+)}-k_0^{(+)})(k^{(+)}+k_0^{(+)}-1)-\frac{1}{4}(n^{(+)})^2 \\
&= -\frac{1}{4}n^{(+)}(n-k+1)+\frac{1}{4}k_0^{(+)}(n-k+1-k_0^{(+)}).
\end{align*}
\end{itemize}
Note that $n=n^{(0)}+n^{(-)}+n^{(+)}$, and $k=n^{(0)}+k^{(-)}+k^{(+)}$.
Therefore by (\ref{0702}), we have
\begin{align*}
\deg_q(\rho')
&= \frac{1}{4}n^2-\frac{1}{8}n^{(0)}(n^{(0)}+2)-\frac{1}{4}(n-n^{(0)})(n-k+1)+I_0'^{(-)}+I_0'^{(+)} \\
&= \frac{1}{4}n(k-1) +I_0'^{(0)}+I_0'^{(-)}+I_0'^{(+)}
\end{align*}
where
\begin{align}\label{0627}
\begin{split}
I_0'^{(0)}
&= -\frac{1}{8}\left[(n^{(0)})^2-2n^{(0)}(n-k)\right] \\
&= \frac{1}{4}n^{(0)}(n-k+1-n^{(0)})+\frac{1}{8}n^{(0)}(n^{(0)}-2)\\
I_0'^{(-)}
&= \begin{cases}
\frac{1}{4}k_0^{(-)}(n-k+1-k_0^{(-)}), & \text{if $\lfloor k^{(-)}/(n-k)\rfloor$ is even};\\
\frac{1}{4}k_0^{(-)}(n-k-1-k_0^{(-)})+\frac{1}{4}(n-k), & \text{if $\lfloor k^{(-)}/(n-k)\rfloor$ is odd},
\end{cases} \\
I_0'^{(+)}
&= \begin{cases}
\frac{1}{4}k_0^{(+)}(n-k-1-k_0^{(+)})+\frac{1}{4}(n-k), & \text{if $\lfloor k^{(+)}/(n-k)\rfloor$ is even};\\
\frac{1}{4}k_0^{(+)}(n-k+1-k_0^{(+)}), & \text{if $\lfloor k^{(+)}/(n-k)\rfloor$ is odd}.
\end{cases}
\end{split}
\end{align}
Note that
\begin{itemize}
\item $I_0'^{(0)}$ is a quadratic equation in $n^{(0)}$ where $0\leq n^{(0)}\leq k$.

\item $I_0'^{(-)}$ is a periodic function of $k^{(-)}$ with period $2(n-k)$.
Note that $0\leq k_0^{(-)}<n-k$,
so in the interval $0\leq k^{(-)}<2(n-k)$,
$I_0'^{(-)}$ achieves its minimum value $0$ at $k^{(-)}=0$.
Next to the minimum value, we have $I_0'^{(-)}=(n-k)/4$ at $k^{(-)}=1$ or $k^{(-)}=n-k$.

\item $I_0'^{(+)}$ is also a periodic function of $k^{(+)}$ with period $2(n-k)$.
In the interval $0\leq k^{(+)}<2(n-k)$,
$I_0'^{(+)}$ achieves its minimum value $0$ at $k^{(+)}=n-k$.
Next to the minimum value, we have $I_0'^{(+)}=(n-k)/4$ at $k^{(+)}=0$ or $k^{(+)}=n-k+1$.
\end{itemize}

Now we want to find the minimum value of $\deg_q(\rho')$ according the following three situations:
\begin{enumerate}
\item Suppose that $0\leq k<n/2$.
Then $0\leq n^{(0)}\leq k<(n-k)$ and $I_0'^{(0)}$ achieves its minimum value at $n^{(0)}=0$.
Because now $0\leq k^{(i)}\leq k<n-k$, we have $\lfloor k^{(i)}/(n-k)\rfloor=0$
where $i=+,-$.
Then
\begin{multline*}
I_0'^{(0)}+I_0'^{(-)}+I_0'^{(+)}
= \frac{1}{4}n^{(0)}(n-k-1-n^{(0)})+\frac{1}{4}k_0^{(-)}(n-k-1-k_0^{(-)}) \\
+\frac{1}{4}k_0^{(+)}(n-k-1-k_0^{(+)})+\frac{1}{8}n^{(0)}(n^{(0)}+2)+2k_0^{(-)}+\frac{1}{4}(n-k).
\end{multline*}
From Lemma~\ref{0621}, we can see that $I_0'^{(0)}+I_0'^{(-)}+I_0'^{(+)}$ achieves its minimum value at
$n^{(0)}=k^{(-)}=0$, i.e., $k^{(+)}=k$.
Then $k_0^{(+)}=k$ and, for this case,
$\deg_q(\rho')$ achieves its minimum value
\[
\frac{1}{4}n(k-1)+\frac{1}{4}k(n-2k+1)+\frac{1}{4}(n-k)
=\frac{1}{2}k(n-k-1).
\]

\item Suppose that $n/2\leq k<2n/3$.
Then $0\leq n-k\leq k$, $k-(n-k)<(n-k)$.
Now $k^{(i)}\leq k$ and so $\lfloor k^{(i)}/(n-k)\rfloor=0,1$ where $i=+,-$.
From (\ref{0627}) and Lemma~\ref{0621}, it is clear that
$I_0'^{(0)}+I_0'^{(-)}+I_0'^{(+)}$ achieves its minimum value at $n^{(0)}=k^{(-)}=0$ i.e.,.
$k^{(+)}=k$, and so $k_0^{(+)}=k-(n-k)=2k-n$
Therefore, for this case the minimum value of $\deg_q(\rho')$ is
\[
\frac{1}{4}n(k-1)+\frac{1}{4}(2k-n)(2n-3k+1)
=\frac{1}{2}(n-k)(3k-n-1).
\]

\item Suppose that $2n/3\leq k<n$.
Then $0\leq (n-k)\leq k$ and $k-(n-k)\geq (n-k)$.
This means that in the interval $0\leq n^{(0)}\leq k$,
the quadratic function $I_0'^{(0)}$ achieves its minimum value at $n^{(0)}=k$.
Then it is not difficult to see that the minimum value of $I_0'^{(0)}+I_0'^{(-)}+I_0'^{(+)}$
occurs in one of the following two cases:
\begin{enumerate}
\item $n^{(0)}=k$, $k^{(-)}=k^{(+)}=0$, and then
\[
I_0'^{(0)}+I_0'^{(-)}+I_0'^{(+)}=-\frac{1}{8}(3k^2-2kn-2n+2k);
\]

\item $n^{(0)}=2k-n$, $k^{(-)}=0$, $k^{(+)}=n-k$, and then
\[
I_0'^{(0)}+I_0'^{(-)}+I_0'^{(+)}=-\frac{1}{8}(2k-n)(4k-3n)=-\frac{1}{8}(8k^2-10kn+3n^2).
\]
\end{enumerate}
Now we compare the two values of $I_0'^{(0)}+I_0'^{(-)}+I_0'^{(+)}$:
\[
-\frac{1}{8}(8k^2-10kn+3n^2)+\frac{1}{8}(3k^2-2kn-2n+2k)
=\frac{1}{8}(n-k)(5k-3n-2).
\]
Note that now we assume that $2n/3\leq k<n$, so $n-k>0$.
If $n\leq 4$, there is no even integer $k$ such that $2n/3\leq k<n$.
If $n\geq 6$, then $5k\geq 10n/3\geq 3n+2$.
This means, for this case, $I_0'^{(0)}+I_0'^{(-)}+I_0'^{(+)}$ achieves its minimum value
at $n^{(0)}=k$ and $k^{(-)}=k^{(+)}=0$.
Therefore, the minimum value $\deg_q(\rho')$ is
\[
\frac{1}{4}n(k-1)-\frac{1}{8}(k^2-2k(n-k))+\frac{1}{4}(n-k)
=\frac{1}{2}k(n-k-1)+\frac{1}{8}k(k+2).
\]
\end{enumerate}
\end{proof}

\subsection{Degree bounds for non-split even orthogonal groups}
In this subsection, we consider the group $\rmO^-_n$.

\begin{lem}\label{0629}
Suppose that $k,n$ are both even and $0\leq k\leq n$.
Then
\[
\overline\deg_q(\rmO^-_n)^k=\frac{1}{2}k(n-k-1)+\frac{1}{4}k^2.
\]
\end{lem}
\begin{proof}
The proof is the same as that of Lemma~\ref{0703}.
\end{proof}

\begin{lem}\label{0630}
Suppose that $n$ is even.
Then
\[
\underline\deg_q(\rmO_n^-)^n=\frac{1}{8}n(n-2).
\]
\end{lem}
\begin{proof}
The proof is the same as that of Lemma~\ref{0704}.
\end{proof}

\begin{lem}\label{0631}
Suppose that $k,n$ are both even and $0\leq k<n$.
Then
\begin{align*}
\underline\deg_q(\rmO^-_n)^k &=\begin{cases}
\frac{1}{2}k(n-k-1)+\frac{1}{8}k(k+2), & \text{if\/ $2n/3\leq k<n$};\\
\frac{1}{2}(3k-n-1)(n-k), & \text{if\/ $n/2< k<2n/3$};\\
\frac{1}{8}(n+4)(n-2), & \text{if\/ $k=n/2$};\\
\frac{1}{2}k(n-k-1), & \text{if\/ $0\leq k<n/2$}.
\end{cases}
\end{align*}
\end{lem}
\begin{proof}
The beginning part of the proof is the same as in the proof of Lemma~\ref{0705}.
So we keep the same notations there.
The only difference is that now $\epsilon^{(+)}=\epsilon=-$.
Again, we have $n=n^{(0)}+n^{(-)}+n^{(+)}$, $k=n^{(0)}+k^{(-)}+k^{(+)}$, and
\begin{align*}
\deg_q(\rho')
&= \frac{1}{4}n(k-1) +I_0'^{(0)}+I_0'^{(-)}+I_0'^{(+)}
\end{align*}
where $I_0'^{(0)}, I_0'^{(-)}$ are the same as in (\ref{0627}),
and by Lemma~\ref{0318}, we have
\begin{equation}
I_0'^{(+)}
= \begin{cases}
\frac{1}{4}k_0^{(+)}(n-k-1-k_0^{(+)})+\frac{1}{4}(n-k), & \text{if $\lfloor k^{(+)}/(n-k)\rfloor$ even};\\
\frac{1}{4}k_0^{(+)}(n-k+1-k_0^{(+)})+(n-k-1), & \text{if $\lfloor k^{(+)}/(n-k)\rfloor$ odd and $k_0^{(+)}=0$};\\
\frac{1}{4}k_0^{(+)}(n-k+1-k_0^{(+)}), & \text{if $\lfloor k^{(+)}/(n-k)\rfloor$ odd and $k_0^{(+)}\neq0$}.
\end{cases}
\end{equation}
Again, we want to find the minimum value of $\deg_q(\rho')$ according the following three situations:
\begin{enumerate}
\item Suppose that $0\leq k<n/2$.
For this situation, $\deg_q(\rho')$ achieves its minimum value at $n^{(0)}=k^{(-)}=0$ and $k^{(+)}=k$.
Now $\lfloor k^{(+)}/(n-k)\rfloor=0$,
so the situation is the same as the case in the proof of Lemma~\ref{0705}.

\item Suppose that $n/2\leq k<2n/3$.
For this case, $\deg_q(\rho')$ achieves its minimum value at $n^{(0)}=k^{(-)}=0$ and $k^{(+)}=k$.
Now $\lfloor k^{(+)}/(n-k)\rfloor=1$ and $k_0^{(+)}=2k-n$.
If $k\neq n/2$, then $k_0^{(+)}\neq 0$ and the situation is the same as the case
in the proof of Lemma~\ref{0705}.
So now we need only to consider the situation that $k=n/2$.
It is not difficult to see that $\deg_q(\rho')$ may achieve its minimum value in the following two
cases:
\begin{enumerate}
\item $k^{(-)}=n^{(0)}=0$ and $k^{(+)}=k$,
then $k_0^{(+)}=0$ and
\[
I_0'^{(0)}+I_0'^{(-)}+I_0'^{(+)}=n-k-1=\frac{1}{2}n-1;
\]

\item $k^{(-)}=0$, $n^{(0)}=2$ and $k^{(+)}=k-2$,
then $k_0^{(+)}=k-2$ and
\[
I_0'^{(0)}+I_0'^{(-)}+I_0'^{(+)}=\frac{1}{2}\left(\frac{1}{2}n-1\right)+\frac{1}{4}\left(\frac{1}{2}n-2\right)
+\frac{1}{4}\cdot\frac{1}{2}n
=\frac{1}{2}n-1
\]
\end{enumerate}
So for the situation $k=n/2$, the minimum value of $\deg_q(\rho')$ is
\[
\frac{1}{2}(3k-n-1)(n-k)+\frac{1}{2}n-1=\frac{1}{4}n\left(\frac{1}{2}n-1\right)+\frac{1}{2}n-1
=\frac{1}{8}(n+4)(n-2).
\]

\item Suppose that $2n/3\leq k<n$.
Similar to the case for $\epsilon=+$ in the proof of Lemma~\ref{0705},
$\deg_q(\rho')$ achieves its minimum value at $n^{(0)}=k$ and $k^{(-)}=k^{(+)}=0$.
So the result is the same as the case for $\epsilon=+$ in Lemma~\ref{0705}.
\end{enumerate}
\end{proof}

\subsection{Proof of Theorem~\ref{0607}}\label{0513}

\begin{proof}[Proof of Theorem~\ref{0607}]
Let $\rho'\in\cale(\rmO^\epsilon_n)$ such that $\Theta\text{\rm -rk}(\rho')=k$.
Note that $k$ must be even.
For $0\leq k\leq n$,
the value $\overline\deg_q(\rmO^+_n)^k$ is obtained in Lemma~\ref{0703}.
For $k=n$, the value $\underline\deg_q(\rmO^+_n)^k$ is obtained in Lemma~\ref{0704}.
For $0\leq k<n$, the value $\underline\deg_q(\rmO^+_n)^k$ is obtained in Lemma~\ref{0705}.
Note that $n(n-2)/8=(3k-n-1)(n-k)/2$ if $k=n/2$.

For $0\leq k\leq n$,
the value $\overline\deg_q(\rmO^-_n)^k$ is obtained in Lemma~\ref{0629}.
For $k=n$, the value $\underline\deg_q(\rmO^-_n)^k$ is obtained in Lemma~\ref{0630}.
For $0\leq k<n$, the value $\underline\deg_q(\rmO^-_n)^k$ is obtained in Lemma~\ref{0631}.
Note that and $(n+4)(n-2)/8=(3k-n-1)(n-k)+(n-k-1)/2$ if $k=n/2$.
\end{proof}

\begin{cor}
Suppose $k$ is even and $n\geq 17$.
If $k<2\sqrt{n+1}-2$, then $\overline\deg_q(\rmO^\epsilon_n)^k<\underline\deg_q(\rmO^\epsilon_n)^{k+2}$.
\end{cor}
\begin{proof}
Because $n\geq 17$, we have $k<k+2<2\sqrt{n+1}<n/2$.
By Theorem~\ref{0607}, we have
\[
\overline\deg_q(\rmO^\epsilon_n)^k
=\frac{1}{4}k(2n-k-2)
<\frac{1}{2}(k+2)(n-k+1)
=\underline\deg_q(\rmO^\epsilon_n)^{k+2}.
\]
\end{proof}
This corollary means that in the range $k<2\sqrt{n+1}-2$,
any irreducible representation of $\rmO^\epsilon_n(q)$ of $\Theta$-rank $k$ has smaller dimension than that of $\Theta$-rank $k+2$
if $q$ is sufficiently large.
Note that the $\Theta$-rank of an irreducible representation of $\rmO^\epsilon_n(q)$ is always even.

\begin{rem}
Note that from Theorem~\ref{0607}, we have
\[
\underline\deg_q(\rmO^-_n)^k=\underline\deg_q(\rmO^+_n)^k+\begin{cases}
n-k-1, & \text{if $k=n/2$};\\
0, & \text{if $k\neq n/2$}.
\end{cases}
\]
\end{rem}

\begin{rem}\label{0632}
Let $\bfG=\rmO^\epsilon_n$ and $\rho\in\cale(\bfG)$ with $\Theta\text{\rm -rk}(\rho)=k$.
The \emph{level} of $\rho$, denoted by $\grl(\rho)$,
is defined in \cite{GLT02} and it is known that
$\grl(\rho)=\Theta\text{\rm -rk}(\rho)/2=k/2$.
Then in \cite{GLT02} Guralnick-Larson-Tiep have the estimate:
\[
q^{nl-2l(l+1)}(q-1)^l\leq \rho(1)\leq \left(\frac{q^n-1}{q-1}\right)^{k/2},
\]
where $l=\lfloor(k+4)/6\rfloor$.
Therefore,
\begin{equation}\label{0626}
l(n-2l-1)\leq\deg_q(\rho)\leq\frac{1}{2}k(n-1).
\end{equation}
The difference between the upper bound in (\ref{0626}) and the maximum value in Theorem~\ref{0607}
is
\[
\frac{1}{2}k(n-1)-\biggl[\frac{1}{2}k(n-k-1)+\frac{1}{4}k^2\biggr]=\frac{1}{4}k^2.
\]

For the lower bound,
if $l$ is replaced by $k/2$,
the lower bound in (\ref{0626}) becomes $k(n-k-1)/2$.
Now the difference $\underline\deg_q(\rmO_n^\epsilon)^k-k(n-k-1)/2$ is in fact equal to
\[
\min\{\,\deg_q(\rho)\mid\rho\in\Irr(\Sp_k(q)),\ \rho\ \text{is $(n-k)^*$-admissible}\,\}.
\]
\end{rem}

\section{Character Degree Bounds for Symplectic Groups}

\subsection{Jordan decomposition}\label{0707}
Let $\bfG'=\Sp_n$ where $n$ is even,
and let $\rho'\in\Irr(G')$ with $\Theta\text{\rm -rk}(\rho')=k$ where $0\leq k\leq n$.
Suppose that $\rho'\in\cale(G',(s'))$ for some semisimple $s'$.
Then
\begin{itemize}
\item $\bfG'^{(0)}$ is a product of unitary groups or general linear groups;

\item $\bfG'^{(-)}=\rmO^{\epsilon^{(-)}}_{n^{(-)}}$ for some even $n^{(-)}$ and $\epsilon^{(-)}=\pm$;

\item $\bfG'^{(+)}=\Sp_{n^{(+)}}$ where for some even $n^{(+)}$,
\end{itemize}
and $n=n^{(0)}+n^{(-)}+n^{(+)}$.
Write $\Xi_{s'}(\rho')=\rho'^{(0)}\otimes\rho'^{(-)}\otimes\rho'^{(+)}$.
By (\ref{0203}) we have
\begin{equation}\label{0701}
\deg_q(\rho')=\frac{1}{4}n(n+2)+I'^{(0)}+I'^{(-)}+I'^{(+)}
\end{equation}
where
\begin{align}
\begin{split}
I'^{(0)} &=\deg_q(\rho'^{(0)})-\deg_q(|G'^{(0)}|_{p'}), \\
I'^{(-)} &=\deg_q(\rho'^{(-)})-\deg_q(|\rmO^{\epsilon^{(-)}}_{n^{(-)}}(q)|_{p'})=\deg_q(\rho'^{(-)})-\frac{1}{4}(n^{(-)})^2, \\
I'^{(+)} &=\deg_q(\rho'^{(+)})-\deg_q(|\Sp_{n^{(+)}}(q)|_{p'})=\deg_q(\rho'^{(+)})-\frac{1}{4}n^{(+)}(n^{(+)}+2).
\end{split}
\end{align}
To ensure $\Theta\text{\rm -rk}(\rho')=k$, the following conditions need be satisfied:
\begin{itemize}
\item if $k$ is even, we need
\begin{itemize}
\item both $\rho'^{(-)},\rho'^{(+)}$ are $(n-k)_*$-admissible,

\item $\rho'^{(+)}$ is of $\Theta$-rank $n^{(+)}+(k-n)$;
\end{itemize}

\item if $k$ is odd, we need
\begin{itemize}
\item both $\rho'^{(-)},\rho'^{(+)}$ are $(n-k-1)_*$-admissible,

\item $\rho'^{(-)}$ is of $\Theta$-rank $n^{(-)}+(k-n-1)$.
\end{itemize}
\end{itemize}

\subsection{Maximum value and minimum value for $k$ even}
In this subsection, we assume that $k$ is even,
and let $k^{(+)}=n^{(+)}+(k-n)$.

\begin{lem}\label{0619}
Suppose that $k$ is even and $0\leq k\leq n$.
Then
\[
\overline\deg_q(\Sp_n)^k=\frac{1}{2}k(n-k+1)+\frac{1}{4}k(k-2).
\]
\end{lem}
\begin{proof}
Because now we are considering the maximum value of $\deg_q(\rho')$,
we may  choose $\rho'^{(0)}, \rho'^{(-)}$ to be the Steinberg representations,
so $I'^{(0)}=-n^{(0)}/2$ and $I'^{(-)}=-n^{(-)}/2$.
We need $\rho'^{(+)}$ to be of $\Theta$-rank $n^{(+)}-(n-k)$,
so by Proposition~\ref{0509}, we have
\[
I'^{(+)}=\frac{1}{4}(n^{(+)}+k-n)(n^{(+)}+n-k)-\frac{1}{4}n^{(+)}(n^{(+)}+2)
=-\frac{1}{2}n^{(+)}-\frac{1}{4}(n-k)^2
\]
Therefore, we have
\[
\deg_q(\rho')
=\frac{1}{4}n(n+2)-\frac{1}{2}n-\frac{1}{4}(n-k)^2
=\frac{1}{2}k(n-k+1)+\frac{1}{4}k(k-2).
\]
\end{proof}

\begin{lem}\label{0706}
We have
\[
\underline\deg_q(\Sp_n)^n=\frac{1}{8}n(n+2).
\]
\end{lem}
\begin{proof}
There is nothing to prove when $n=0$,
so we assume that $n\geq 2$.
Now $k=n$.
Then we must have $n^{(-)}=0$ and need $\rho'^{(+)}$ to be of $\Theta$-rank $n^{(+)}$, i.e.,
the Steinberg representation (\cf.~\cite{pan-theta-rank} corollary 3.14).
Because now we are considering the minimum value,
we may choose $\bfG^{(0)}=\rmU_{n^{(0)}/2}$ and $\rho'^{(0)}$ to be the trivial representation.
Then $I'^{(0)}=-n^{(0)}(n^{(0)}+2)/8$, $I'^{(-)}=0$ and $I'^{(+)}=-n^{(+)}/2$.
Hence
\[
\deg_q(\rho')=\frac{1}{4}n(n+2)-\frac{1}{8}n^{(0)}(n^{(0)}+2)-\frac{1}{2}n^{(+)}
=\frac{1}{4}n^2-\frac{1}{8}n^{(0)}(n^{(0)}-2).
\]
Clearly, the minimum value of $\deg_q(\rho')$ is $n(n+2)/8$ when $n^{(0)}=n$.
\end{proof}

\begin{lem}\label{0617}
Suppose that $k$ is even and $0\leq k<n$.
\[
\underline\deg_q(\Sp_n)^k=\begin{cases}
\frac{1}{2}k(n-k+1)+\frac{1}{8}k(k-2), & \text{if\/ $2(n+1)/3\leq k<n$};\\
\frac{1}{2}(3k-n-2)(n-k+1),
& \text{if\/ $(n+1)/2\leq k<2(n+1)/3$};\\
\frac{1}{2}k(n-k+1),
& \text{if\/ $0\leq k<(n+1)/2$}.
\end{cases}
\]
\end{lem}
\begin{proof}
Keep the notations in Subsection~\ref{0707}.
To achieve the minimal value of $\deg_q(\rho')$, we can take $\bfG'^{(0)}=\rmU_{n^{(0)}/2}$
and $\rho'^{(0)}$ to be the trivial character and then
\[
I'^{(0)}
=-\frac{1}{8}n^{(0)}(n^{(0)}+2).
\]
For $I'^{(-)}$, we need $\rho'^{(-)}$ to be $(n-k)_*$-admissible.
As in the proof of Lemma~\ref{0705} we may assume that $\epsilon^{(-)}=+$.
Let $k^{(-)}=n^{(-)}$ and $k^{(-)}\equiv k_0^{(-)}\pmod{n-k}$ where $0\leq k_0^{(-)}<n-k$.
Hence by Lemma~\ref{0511}
\begin{itemize}
\item if $\lfloor k^{(-)}/(n-k)\rfloor$ is even, then as in the proof of Lemma~\ref{0705} we have
\begin{align*}
I'^{(-)}
&=-\frac{1}{4}k^{(-)}(n-k+1)+\frac{1}{4}k_0^{(-)}(n-k+1-k_0^{(-)}) \\
&=-\frac{1}{4}k^{(-)}(n-k+2)+\frac{1}{4}k_0^{(-)}(n-k+2-k_0^{(-)})+\frac{1}{4}(k^{(-)}-k_0^{(-)});
\end{align*}

\item if $\lfloor k^{(-)}/(n-k)\rfloor$ is odd, then
\begin{align*}
I'^{(-)}
&=-\frac{1}{4}k^{(-)}(n-k+2)+\frac{1}{4}k_0^{(-)}(n-k+2-k_0^{(-)})+\frac{1}{4}(n-k+k^{(-)}-k_0^{(-)}).
\end{align*}
\end{itemize}
For $I'^{(+)}$, we need $\rho'^{(+)}$ to be of $\Theta$-rank $k^{(+)}$ where
$k^{(+)}=n^{(+)}-(n-k)$.
Let $k_0^{(+)}\equiv k^{(+)}\pmod{n-k+1}$ and $0\leq k_0^{(+)}<n-k+1$.
Hence by Proposition~\ref{0509}
\begin{itemize}
\item if $\lfloor k^{(+)}/(n-k+1)\rfloor$ is even, then
\begin{align*}
I'^{(+)}
&=\tfrac{1}{4}(n^{(+)}-k_0^{(+)}+1)(n^{(+)}-n+k+k_0^{(+)}-1)+\frac{1}{4}(n-k+1)-\frac{1}{4}n^{(+)}(n^{(+)}+2) \\
&=-\frac{1}{4}n^{(+)}(n-k+2)+\frac{1}{4}k_0^{(+)}(n-k+2-k_0^{(+)});
\end{align*}

\item if $\lfloor k^{(+)}/(n-k+1)\rfloor$ is odd, then
\begin{align*}
I'^{(+)}
&=-\frac{1}{4}n^{(+)}(n-k+2)+\frac{1}{4}k_0^{(+)}(n-k+2-k_0^{(+)})-\frac{1}{4}(n-k+1)
\end{align*}
\end{itemize}

Note that $n=n^{(0)}+n^{(-)}+n^{(+)}$, $k^{(-)}=n^{(-)}$, and $k=n^{(0)}+k^{(-)}+k^{(+)}$.
Then
\begin{align}\label{0622}
\begin{split}
\deg_q(\rho')
&= \frac{1}{4}n(n+2)-\frac{1}{8}n^{(0)}(n^{(0)}+2)-\frac{1}{4}(n-n^{(0)})(n-k+2)+I'^{(-)}_0+I_0'^{(+)} \\
&= \frac{1}{4}nk+I_0'^{(0)}+I_0'^{(-)}+I_0'^{(+)}
\end{split}
\end{align}
where
\begin{align}\label{0623}
\begin{split}
I_0'^{(0)}
&=-\frac{1}{8}\left[(n^{(0)})^2-2n^{(0)}(n-k+1)\right] \\
&=\frac{1}{4}n^{(0)}(n-k+2-n^{(0)})+\frac{1}{8}n^{(0)}(n^{(0)}-2), \\
I_0'^{(-)}
&=\begin{cases}
\frac{1}{4}k_0^{(-)}(n-k+2-k_0^{(-)})+\frac{1}{4}(k^{(-)}-k_0^{(-)}), & \text{if $\lfloor k^{(-)}/(n-k)\rfloor$ is even};\\
\frac{1}{4}k_0^{(-)}(n-k+2-k_0^{(-)})+\frac{1}{4}(n-k+k^{(-)}-k_0^{(-)}), & \text{if $\lfloor k^{(-)}/(n-k)\rfloor$ is odd},
\end{cases} \\
I_0'^{(+)}
&=\begin{cases}
\frac{1}{4}k_0^{(+)}(n-k+2-k_0^{(+)}), & \text{if $\lfloor k^{(+)}/(n-k+1)\rfloor$ is even};\\
\frac{1}{4}k_0^{(+)}(n-k+2-k_0^{(+)})-\frac{1}{4}(n-k+1), & \text{if $\lfloor k^{(+)}/(n-k+1)\rfloor$ is odd.}
\end{cases}
\end{split}
\end{align}

Now we want to find the minimum value of $\deg_q(\rho')$ according the following three situations:
\begin{enumerate}
\item Suppose that $0\leq k< n/2$.
Now $0\leq k^{(i)}\leq k<n-k$ for $i=+,-$,
we have $\lfloor k^{(-)}/(n-k)\rfloor=\lfloor k^{(+)}/(n-k+1)\rfloor=0$,
and hence
\begin{multline*}
I_0'^{(0)}+I_0'^{(-)}+I_0'^{(+)}
=\frac{1}{4}n^{(0)}(n-k+2-n^{(0)})+\frac{1}{4}k_0^{(-)}(n-k+2-k_0^{(-)}) \\
+\frac{1}{4}k_0^{(+)}(n-k+2-k_0^{(+)})+\frac{1}{8}n^{(0)}(n^{(0)}-2)+\frac{1}{4}(k^{(-)}-k_0^{(-)}).
\end{multline*}
By Lemma~\ref{0621}, we see that $I_0'^{(0)}+I_0'^{(-)}+I_0'^{(+)}$ achieves its minimum value when
$n^{(0)}=k^{(-)}=0$ and $k^{(+)}=k=k_0^{(+)}$.
Then by (\ref{0622}) the minimum value of $\deg_q(\rho')$ is
\begin{align*}
\frac{1}{4}nk+\frac{1}{4}k(n-2k+2)=\frac{1}{2}k(n-k+1).
\end{align*}

\item Suppose that $\frac{1}{2}n\leq k<\frac{2}{3}n$.
Then $k-(n-k)<n-k$,
so $\lfloor k^{(-)}/(n-k)\rfloor=0,1$ and $\lfloor k^{(+)}/(n-k+1)\rfloor=0,1$.
From (\ref{0623}) and Lemma~\ref{0621}, it is clear that $I_0'^{(0)}+I_0'^{(-)}+I_0'^{(+)}$
achieves its minimum value at $n^{(0)}=k^{(-)}=0$, $k^{(+)}=k$.
Now $k_0^{(-)}=0$ and $k_0^{(+)}=k-(n-k+1)=2k-n+1$.
Then by (\ref{0622}) the minimum value of $\deg_q(\rho')$ is
\[
\frac{1}{4}nk+\frac{1}{4}(2k-n-1)(2n-3k+3)-\frac{1}{4}(n-k+1)
=\frac{1}{2}(n-k+1)(3k-n-2).
\]

\item Suppose that $2(n+1)/3\leq k<n$.
Then $0\leq (n-k+1)\leq k$ and $k-(n-k+1)\geq (n-k+1)$.
This means that for the interval $0\leq n^{(0)}\leq k$,
the quadratic function $I_0'^{(0)}$ achieves its minimum value at $n^{(0)}=k$.
Then the minimum value of $I_0'^{(0)}+I_0'^{(-)}+I_0'^{(+)}$ occurs in one the following
two situations:
\begin{enumerate}
\item $n^{(0)}=k$, $k^{(-)}=k^{(+)}=0$, and
\[
I_0'^{(0)}+I_0'^{(-)}+I_0'^{(+)}
=\frac{1}{8}k(2n-3k+2);
\]

\item $n^{(0)}=k-(n-k+1)$, $k^{(-)}=0$, $k^{(+)}=n-k+1$, and
\[
I_0'^{(0)}+I_0'^{(-)}+I_0'^{(+)}
=\frac{1}{8}k(2n-3k+2)+\frac{1}{8}(n-k+1)(5k-3n-5).
\]
\end{enumerate}
Now $2(n+1)/3\leq k<n$, so $n-k+1\geq 0$.
If $n\leq 4$, there is no even $k$ such that $2(n+1)/3\leq k<n$.
If $n\geq 6$, then $5k\geq 10(n+1)/3\geq 3n+5$.
This means, for this case, $I_0'^{(0)}+I_0'^{(-)}+I_0'^{(+)}$ achieves its minimum value
at $n^{(0)}=k$ and $k^{(-)}=k_0^{(-)}=k^{(+)}=k_0^{(+)}=0$.
Therefore, the minimum value of $\deg_q(\rho')$ is
\[
\frac{1}{4}nk+\frac{1}{8}k(2n-3k+2)=\frac{1}{2}k(n-k+1)+\frac{1}{8}k(k-2).
\]
\end{enumerate}
\end{proof}

\subsection{Maximum value and minimum value for $k$ odd}
In this subsection, we assume that $k$ is odd.

\begin{lem}\label{0620}
Suppose that $k$ is odd and $1\leq k<n$.
Then
\[
\overline\deg_q(\Sp_n)^k=\frac{1}{2}k(n-k+1)+\frac{1}{4}(k-1)^2.
\]
\end{lem}
\begin{proof}
Because now we are considering the maximum value of $\deg_q(\rho')$,
we may  choose $\rho'^{(0)}, \rho'^{(+)}$ to be the Steingerg characters,
so $I'^{(0)}=-n^{(0)}/2$ and $I'^{(+)}=-n^{(+)}/2$.
We need $\rho'^{(-)}$ to be of $\Theta$-rank $n^{(+)}-(n-k+1)$,
so by Proposition~\ref{0313}, we have
\begin{align*}
I'^{(-)}
&= \frac{1}{4}(n^{(-)}+k-n-1)(n^{(-)}+n-k-1)-\frac{1}{4}(n^{(-)})^2 \\
&= -\frac{1}{2}n^{(-)}-\frac{1}{4}(n-k-1)(n-k+1).
\end{align*}
Therefore,
\[
\deg_q(\rho')
=\frac{1}{4}n(n+2)-\frac{1}{2}n-\frac{1}{4}(n-k-1)(n-k+1)
=\frac{1}{2}k(n-k+1)+\frac{1}{4}(k-1)^2.
\]
\end{proof}

\begin{lem}\label{0618}
Suppose that $k$ is odd and $1\leq k<n$.
Then
\[
\underline\deg_q(\Sp_n)^k=\begin{cases}
\frac{1}{2}k(n-k+1)+\frac{1}{8}(k-1)^2, & \text{if\/ $2n/3+1\leq k<n$};\\
\frac{1}{2}(3k-n-2)(n-k+1)+\frac{1}{2}(2k-n-2), & \text{if\/ $n/2+1\leq k< 2n/3+1$};\\
\frac{1}{2}k(n-k+1), & \text{if\/ $1\leq k< n/2+1$}.
\end{cases}
\]
\end{lem}
\begin{proof}
To achieve the minimal value of $\deg_q(\rho')$, we can take $G'^{(0)}=\rmU_{n^{(0)}/2}(q)$
and $\rho^{(0)}$ to be the trivial representation and then
$I'^{(0)}=-n^{(0)}(n^{(0)}+2)/8$.

We need $\rho'^{(-)}$ to be of $\Theta$-rank $k^{(-)}$ where $k^{(-)}=n^{(-)}-n+k-1$.
Let $k_0^{(-)}=k^{(-)}\pmod{n-k-1}$ and $0\leq k_0^{(-)}<n-k-1$.
Hence by Proposition~\ref{0313}
\begin{itemize}
\item if $\lfloor k^{(-)}/(n-k+1)\rfloor$ is even, then
\begin{align*}
I'^{(-)}
&=\frac{1}{4}(n^{(-)}-k_0^{(-)}-1)(n^{(-)}-n+k+k_0^{(-)}-1)-\frac{1}{4}(n^{(-)})^2 \\
&=-\frac{1}{4}n^{(-)}(n-k+2)+\frac{1}{4}k_0^{(-)}(n-k-k_0^{(-)})+\frac{1}{4}(n-k+1) \\
&=-\frac{1}{4}n^{(-)}(n-k+1)+\frac{1}{4}k_0^{(-)}(n-k+1-k_0^{(-)})-\frac{1}{4}(k^{(-)}+k_0^{(-)}),
\end{align*}

\item if $\lfloor k^{(-)}/(n-k+1)\rfloor$ is odd, then
\begin{align*}
I'^{(-)}
&=\frac{1}{4}(n^{(-)}-k_0^{(-)})(n^{(-)}-n+k+k_0^{(-)}-2)-\frac{1}{4}(n^{(-)})^2 \\
&=-\frac{1}{4}n^{(-)}(n-k+2)+\frac{1}{4}k_0^{(-)}(n-k+2-k_0^{(-)}) \\
&=-\frac{1}{4}n^{(-)}(n-k+1)+\frac{1}{4}k_0^{(-)}(n-k+1-k_0^{(-)})+\frac{1}{4}(k_0^{(-)}-n+k-1-k^{(-)}).
\end{align*}
\end{itemize}

We need both $\rho'^{(+)}$ to be $(n-k-1)_*$-admissible.
Let $k_0^{(+)}=k^{(+)}\pmod{n-k}$ and $0\leq k_0^{(+)}<n-k$.
Hence by Lemma~\ref{0321}
\begin{itemize}
\item if $\lfloor k^{(+)}/(n-k)\rfloor$ is even, then
\begin{align*}
I'^{(+)}
&=\frac{1}{4}(k^{(+)}-k_0^{(+)})(k^{(+)}-n+k+k_0^{(+)}+1)-\frac{1}{4}k^{(+)}(k^{(+)}+2) \\
&=-\frac{1}{4}k^{(+)}(n-k+1)+\frac{1}{4}k_0^{(+)}(n-k+1-k_0^{(+)})-\frac{1}{2}k_0^{(+)}
\end{align*}

\item if $\lfloor k^{(+)}/(n-k)\rfloor$ is odd, then
\begin{align*}
I'^{(+)}
&=\frac{1}{4}(k^{(+)}-k_0^{(+)})(k^{(+)}-n+k+k_0^{(+)}+1)+\frac{1}{4}(n-k)-\frac{1}{4}k^{(+)}(k^{(+)}+2) \\
&=-\frac{1}{4}k^{(+)}(n-k+1)+\frac{1}{4}k_0^{(+)}(n-k+1-k_0^{(+)})+\frac{1}{4}(n-k-2k_0^{(+)}).
\end{align*}
\end{itemize}

Note that $n=n^{(0)}+n^{(-)}+n^{(+)}$, $k^{(+)}=n^{(+)}$, and
$k-1=k^{(0)}+k^{(-)}+k^{(+)}$.
Now we have
\begin{align}\label{0624}
\begin{split}
 \deg_q(\rho')
&=\frac{1}{4}n(n+2)-\frac{1}{8}n^{(0)}(n^{(0)}+2)-\frac{1}{4}(n-n^{(0)})(n-k+1)+I_0'^{(-)}+I_0'^{(+)} \\
&=\frac{1}{4}n(k+1)+I_0'^{(0)}+I_0'^{(-)}+I_0'^{(+)}
\end{split}
\end{align}
where
\begin{align}\label{0625}
\begin{split}
I'^{(0)}
&= -\frac{1}{8}\left[(n^{(0)})^2-2n^{(0)}(n-k)\right] \\
&= \frac{1}{4}n^{(0)}(n-k+1-n^{(0)})+\frac{1}{8}n^{(0)}(n^{(0)}-2), \\
I'^{(-)}
&=\begin{cases}
\frac{1}{4}k_0^{(-)}(n-k+1-k_0^{(-)})-\frac{1}{4}(k^{(-)}+k_0^{(-)}), & \text{if $\lfloor k^{(-)}/(n-k+1)\rfloor$ is even};\\
\frac{1}{4}k_0^{(-)}(n-k+1-k_0^{(-)})-\frac{1}{4}(n-k+1+k^{(-)}-k_0^{(-)}), & \text{if $\lfloor k^{(-)}/(n-k+1)\rfloor$ is odd},
\end{cases} \\
I'^{(+)}
&=\begin{cases}
\frac{1}{4}k_0^{(+)}(n-k+1-k_0^{(+)})-\frac{1}{2}k_0^{(+)}, & \text{if $\lfloor k^{(+)}/(n-k)\rfloor$ is even};\\
\frac{1}{4}k_0^{(+)}(n-k+1-k_0^{(+)})+\frac{1}{4}(n-k-2k_0^{(+)}), & \text{if $\lfloor k^{(+)}/(n-k)\rfloor$ is odd}.
\end{cases}
\end{split}
\end{align}

Note that $I_0'^{(0)}$ is a quadratic equation in $k^{(0)}$ which achieves
its maximum value at $k^{(0)}=n-k$.
Now we consider the following situations:
\begin{enumerate}
\item Suppose that $1\leq k<n/2+1$.
Note that $n$ is even, so we have $k<(n+1)/2$.
Then $k^{(i)}\leq k-1<n-k$ for $i=\pm$.
So we have $\lfloor k^{(-)}/(n-k+1)\rfloor=\lfloor k^{(+)}/(n-k)\rfloor=0$.
Hence
\begin{multline*}
I_0'^{(0)}+I_0'^{(-)}+I_0'^{(+)}
=\frac{1}{4}n^{(0)}(n-k+1-n^{(0)})+\frac{1}{4}k_0^{(-)}(n-k+1-k_0^{(-)}) \\
+\frac{1}{4}k_0^{(+)}(n-k+1-k_0^{(+)})+\frac{1}{8}n^{(0)}(n^{(0)}-2)-\frac{1}{4}(k^{(-)}+k_0^{(-)}+2k_0^{(+)}).
\end{multline*}
Note that $n^{(0)}$ is always even.
By Lemma~\ref{0621},
it is not difficult to see that
$I_0'^{(0)}+I_0'^{(-)}+I_0'^{(+)}$ achieves its minimum value when
$n^{(0)}=k^{(+)}=0$ and $k^{(-)}=k-1$.
So $k_0^{(+)}=0$, $k_0^{(-)}=k-1$,
and the minimum value of $\deg_q(\rho')$ is
\[
\frac{1}{4}n(k+1)+\frac{1}{4}(k-1)(n-2k+2)-\frac{1}{4}(2k-2)
=\frac{1}{2}k(n-k+1).
\]

\item Suppose that $n/2+1\leq k<2n/3+1$.

\begin{enumerate}
\item Suppose that $n/2+1\leq k<(2n+1)/3$.
Then $k-1-(n-k)<n-k$,
so $\lfloor k^{(-)}/(n-k+1)\rfloor=0,1$ and $\lfloor k^{(+)}/(n-k)\rfloor=0,1$.
From (\ref{0625}) and Lemma~\ref{0621},
we see that $I_0'^{(0)}+I_0'^{(-)}+I_0'^{(+)}$ achieves its minimum value when
$n^{(0)}=k^{(+)}=0$, $k^{(-)}=k-1$.
So $k_0^{(+)}=0$, $k_0^{(-)}=2k-n-2$ and
\[
I_0'^{(0)}+I_0'^{(-)}+I_0'^{(+)}
=\frac{1}{4}(2k-n-2)(2n-3k+3)+\frac{1}{4}(2k-2n-2);
\]

\item Suppose that $(2n+1)/3\leq k<2n/3+1$.
Then the minimum value of $I_0'^{(0)}+I_0'^{(-)}+I_0'^{(+)}$ will occur at one of the following
two situations:
\begin{enumerate}
\item $n^{(0)}=k^{(+)}=0$, $k^{(-)}=k-1$, then $k_0^{(+)}=0$, $k_0^{(-)}=2k-n-2$, and
\[
I_0'^{(0)}+I_0'^{(-)}+I_0'^{(+)}
=\frac{1}{4}(2k-n-2)(2n-3k+3)+\frac{1}{4}(2k-2n-2);
\]
\item $n^{(0)}=k-1$, $k^{(-)}=k^{(+)}=0$, then $k_0^{(-)}=k_0^{(+)}=0$, and
\[
I_0'^{(0)}+I_0'^{(-)}+I_0'^{(+)}
=\frac{1}{8}(k-1)(2n-3k+1).
\]
\end{enumerate}
It is not difficult to see that
\begin{multline*}
\frac{1}{8}(k-1)(2n-3k+1)-\frac{1}{4}(2k-n-2)(2n-3k+3)-\frac{1}{4}(2k-2n-2) \\
=\frac{1}{8}(2n-3k+5)(2n-3k+3)\geq 0.
\end{multline*}
\end{enumerate}
Now for both (a) and (b), the minimum value of $\deg_q(\rho')$ is
\begin{multline*}
\frac{1}{4}n(k+1)+\frac{1}{4}(2k-n-2)(2n-3k+3)+\frac{1}{4}(2k-2n-2) \\
=\frac{1}{2}(3k-n-2)(n-k+1)+\frac{1}{2}(2k-n-2).
\end{multline*}

\item Suppose that $2n/3+1\leq k<n$.
Then $k-1-(n-k)\geq n-k$ and the minimum value of $I_0'^{(0)}+I_0'^{(-)}+I_0'^{(+)}$ will occur at the following
two situations:
\begin{enumerate}
\item $n^{(0)}=k-1$, $k^{(-)}=k^{(+)}=0$,
then $k_0^{(-)}=k_0^{(+)}=0$ and
\[
I_0'^{(0)}+I_0'^{(-)}+I_0'^{(+)}
=\frac{1}{8}(k-1)(2n-3k+1);
\]

\item $n^{(0)}=2k-n-2$, $k^{(-)}=n-k+1$, $k^{(+)}=0$,
then $\lfloor k^{(-)}/(n-k+1)\rfloor=1$, $k_0^{(-)}=k_0^{(+)}=0$ and
\[
I_0'^{(0)}+I_0'^{(-)}+I_0'^{(+)}
=\frac{1}{8}(k-1)(2n-3k+1)+\frac{1}{8}(n-k+1)(5k-3n-7).
\]
\end{enumerate}
If $n=2,4$, there is no odd $k$ such that $(2n+3)/3\leq k<n$.
If $n\geq 6$, we have $5k-3n-7\geq 5(2n+3)/3-3n-7=n/3-2\geq 0$.
Therefore for this case,
the minimum value of $\deg_q(\rho')$ is
\[
\frac{1}{4}n(n+2)-\frac{1}{8}(k-1)(k+1)-\frac{1}{4}(n-k+1)^2
=\frac{1}{2}k(n-k+1)+\frac{1}{8}(k-1)^2.
\]
\end{enumerate}
\end{proof}

\subsection{Proof of Theorem~\ref{0609}}\label{0628}

\begin{proof}[Proof of Theorem~\ref{0609}]
For $k$ even, the value $\overline\deg_q(\Sp_n)^k$ is obtained in Lemma~\ref{0619},
and the value $\underline\deg_q(\Sp_n)^k$ is obtained in Lemma~\ref{0617} and Lemma~\ref{0706}.
For $k$ odd, the value $\overline\deg_q(\Sp_n)^k$ is obtained in Lemma~\ref{0620},
and the value $\underline\deg_q(\Sp_n)^k$ is obtained in Lemma~\ref{0618}.
\end{proof}

\begin{cor}\label{0709}
Suppose $n$ is even and $n\geq 8$.
If $k<\sqrt{2n}-1$, then $\overline\deg_q(\Sp_n)^k<\underline\deg_q(\Sp_n)^{k+1}$.
\end{cor}
\begin{proof}
If $n\geq 8$ even and $k<\sqrt{2n}-1$,
then $k+1<\sqrt{2n}\leq n/2$.
By Theorem~\ref{0609}, we have
\[
\overline\deg_q(\Sp_n)^k
\leq\frac{1}{4}(k(2n-k)+1)
<\frac{1}{2}(k+1)(n-k)
=\underline\deg_q(\Sp_n)^{k+1}.
\]
\end{proof}

\begin{rem}
Corollary~\ref{0709} is already in \cite{gurevich-howe} proposition~4.2.1.
Note that our ``$n$'' is equal to ``$2n$'' there.
\end{rem}

\begin{rem}\label{0708}
Let $\bfG=\Sp_n$, $\rho\in\Irr(G)$ with $\Theta\text{\rm -rk}(\rho)=k$.
Now $\grl(\rho)=\Theta\text{\rm -rk}(\rho)=k$ and in \cite{GLT02} Guralnick-Larson-Tiep have the estimate:
\[
q^{\frac{l(n-(l+1)}{2}}\left(\frac{q-1}{2}\right)^l\leq \rho(1)\leq \left(\frac{q^\frac{n}{2}+1}{2}\right)^k
\]
where $l=\lfloor(k+2)/3\rfloor$.
Therefore,
\begin{equation}\label{0101}
\frac{1}{2}l(n-l+1)\leq\deg_q(\rho)\leq\frac{1}{2}nk
\end{equation}
The difference between the upper bound in (\ref{0101}) and the maximum value in Theorem~\ref{0609}
is $k^2/4$ if $k$ is even, and the difference is $(k^2-1)/4$ if $k$ is odd.
If $l$ is replaced by $k$,
then the lower bound in (\ref{0101}) becomes $k(n-k+1)/2$.
Now the difference $\underline\deg_q(\Sp_n)^k-k(n-k+1)/2$ is
\[
\min\{\,\deg_q(\rho)\mid \rho\in\cale(\rmO^\epsilon_k),\ \text{$\rho$ is $(n-k)^*$-admissible}\,\}.
\]
\end{rem}

\section{Character Degree Bounds for Odd Orthogonal Groups}

\subsection{Lusztig correspondence}\label{0804}
Let $\bfG'=\SO_n$ where $n$ is odd.
Let $\rho'\in\Irr(G')$ such that $\Theta\text{\rm -rk}(\rho')=k$ where $k$ is an even integer such that $0\leq k<n$.
Suppose that $\rho'\in\cale(G',(s'))$ for some semisimple $s'$.
Then
\begin{itemize}
\item $\bfG'^{(0)}$ is a product of unitary groups or general linear groups;

\item $\bfG'^{(-)}=\Sp_{n^{(-)}}$ for some even $n^{(-)}$;

\item $\bfG'^{(+)}=\Sp_{n^{(+)}}$ for some even $n^{(+)}$,
\end{itemize}
and $n^{(0)}+n^{(-)}+n^{(+)}=n-1$.
Write $\Xi_{s'}(\rho')=\rho'^{(0)}\otimes\rho'^{(-)}\otimes\rho'^{(+)}$,
and by (\ref{0203}) we have
\begin{equation}\label{0803}
\deg_q(\rho')=\frac{1}{4}(n-1)(n+1)+I'^{(0)}+I'^{(-)}+I'^{(+)}
\end{equation}
where
\begin{align}
\begin{split}
I'^{(0)} &=\deg_q(\rho'^{(0)})-\deg_q(|G'^{(0)}|_{p'}), \\
I'^{(-)} &=\deg_q(\rho'^{(-)})-\deg_q(|\Sp_{n^{(-)}}(q)|_{p'})=\deg_q(\rho'^{(-)})-\frac{1}{4}n^{(-)}(n^{(-)}+2), \\
I'^{(+)} &=\deg_q(\rho'^{(+)})-\deg_q(|\Sp_{n^{(+)}}(q)|_{p'})=\deg_q(\rho'^{(+)})-\frac{1}{4}n^{(+)}(n^{(+)}+2).
\end{split}
\end{align}
In order to ensure $\Theta\text{\rm -rk}(\rho')=k$, we need
\begin{itemize}
\item both $\rho'^{(-)},\rho'^{(+)}$ are $(n-k-1)_*$-admissible,

\item either $\rho'^{(-)}$ is of $\Theta$-rank $n^{(-)}+(k-n+1)$ or
$\rho'^{(+)}$ is of $\Theta$-rank $n^{(+)}+(k-n+1)$.
\end{itemize}
As in Subsection~\ref{0601}, we may assume that $\rho'^{(+)}$ is of $\Theta$-rank $n^{(+)}+(k-n+1)$.

\subsection{Maximum value and Minimum Value for $0\leq k<n$}

\begin{lem}\label{0801}
Suppose that $k$ is even, $n$ is odd and $0\leq k<n$.
Then
\[
\overline\deg_q(\SO_n)^k=\frac{1}{2}k(n-k-1)+\frac{1}{4}k^2.
\]
\end{lem}
\begin{proof}
To find the maximum value of $\deg_q(\rho')$,
we put $\rho'^{(0)},\rho'^{(-)}$ to be the Steinberg representations of $G'^{(0)},G'^{(-)}$ respectively,
and $\rho'^{(+)}$ to be of $\Theta$-rank $n^{(+)}-(n-k-1)$.
Then from the proof Proposition~\ref{0509}, we know that
\begin{align*}
I'^{(0)} &=-\frac{1}{2}n^{(0)}, \\
I'^{(-)} &=\frac{1}{4}(n^{(-)})^2-\frac{1}{4}n^{(-)}(n^{(-)}+2)=-\frac{1}{2}n^{(-)}, \\
I'^{(+)} &=\frac{1}{4}(n^{(+)}+k-n+1)(n^{(+)}+n-k-1)-\frac{1}{4}n^{(+)}(n^{(+)}+2) \\
 &=-\frac{1}{4}(n-k-1)^2-\frac{1}{2}n^{(+)}.
\end{align*}
Then by (\ref{0803}), we have
\begin{align*}
\deg_q(\rho')
&=\frac{1}{4}(n-1)(n+1)-\frac{1}{2}n^{(0)}-\frac{1}{2}n^{(-)}-\frac{1}{2}n^{(+)}-\frac{1}{4}(n-k-1)^2 \\
&=\frac{1}{2}k(n-k-1)+\frac{1}{4}k^2.
\end{align*}
\end{proof}

\begin{lem}\label{0802}
Suppose that $k$ is even, $n$ is odd and $0\leq k<n$.
Then
\begin{align*}
\underline\deg_q(\SO_n)^k &=\begin{cases}
\frac{1}{2}k(n-k-1)+\frac{1}{8}k(k+2), & \text{if\/ $2n/3\leq k<n$};\\
\frac{1}{2}(n-k)(3k-n-1), & \text{if\/ $n/2\leq k<2n/3$};\\
\frac{1}{2}k(n-k-1), & \text{if\/ $0\leq k<n/2$}.
\end{cases}
\end{align*}
\end{lem}
\begin{proof}
Keep the notations in Subsection~\ref{0804}.
Because now we want to consider the minimum value of $\deg_q(\rho')$ and
there is not restriction on $\rho'^{(0)}$, we may assume that
$\bfG'^{(0)}=\rmU_{n^{(0)}/2}$ and $\rho'^{(0)}$ is trivial.
So
\[
I'^{(0)}=-\frac{1}{8}n^{(0)}(n^{(0)}+2).
\]

We need $\rho'^{(-)}$ to be $(n-k-1)_*$-admissible.
Let $k^{(-)}=n^{(-)}$ and $k_0^{(-)}\equiv k^{(-)}\pmod{n-k}$ where $0\leq k_0^{(-)}<n-k$.
Now by Lemma~\ref{0321},
\begin{itemize}
\item if $\lfloor k^{(+)}/(n-k)\rfloor$ is even, then
\begin{align*}
I'^{(-)}
&=\frac{1}{4}(n^{(-)}-k_0^{(-)})(n^{(-)}-n+k+1+k_0^{(-)})-\frac{1}{4}n^{(-)}(n^{(-)}+2) \\
&=-\frac{1}{4}n^{(-)}(n-k+1)+\frac{1}{4}k_0^{(-)}(n-k+1-k_0^{(-)})-\frac{1}{2}k_0^{(-)};
\end{align*}

\item if $\lfloor k^{(-)}/(n-k)\rfloor$ is odd, then
\begin{align*}
I'^{(-)}
&= -\frac{1}{4}n^{(-)}(n-k+1)+\frac{1}{4}k_0^{(-)}(n-k+1-k_0^{(-)})+\frac{1}{4}(n-k)-\frac{1}{2}k_0^{(-)}.
\end{align*}
\end{itemize}

We need $\rho'^{(+)}$ to be of $\Theta$-rank $k^{(+)}$ where $k^{(+)}=n^{(+)}+k-n+1$.
Let $k_0^{(+)}\equiv k^{(+)}\pmod{n-k}$ and $0\leq k_0^{(+)}<n-k$.
Now by Proposition~\ref{0509},
\begin{itemize}
\item if $\lfloor k^{(+)}/(n-k)\rfloor$ is even, then
\begin{align*}
I'^{(+)}
&= \frac{1}{4}(n^{(+)}-k_0^{(+)}+1)(n^{(+)}-n+k+k_0^{(+)})+\frac{1}{4}(n-k)-\frac{1}{4}n^{(+)}(n^{(+)}+2) \\
&= -\frac{1}{4}n^{(+)}(n-k+1)+\frac{1}{4}k_0^{(+)}(n-k+1-k_0^{(+)});
\end{align*}

\item if $\lfloor k^{(+)}/(n-k)\rfloor$ is odd, then
\begin{align*}
I'^{(+)}
&=-\frac{1}{4}n^{(+)}(n-k+1)+\frac{1}{4}k_0^{(+)}(n-k+1-k_0^{(+)})-\frac{1}{4}(n-k).
\end{align*}
\end{itemize}
Note that $n-1=n^{(0)}+n^{(-)}+n^{(+)}$, and $k=n^{(0)}+k^{(-)}+k^{(+)}$.
Then by (\ref{0803}), we have
\begin{align}\label{0806}
\begin{split}
& \deg_q(\rho') \\
&= \frac{1}{4}(n-1)(n+1)-\frac{1}{8}n^{(0)}(n^{(0)}+2)-\frac{1}{4}(n-1-n^{(0)})(n-k+1)+I_0'^{(-)}+I_0'^{(+)} \\
&= \frac{1}{4}k(n-1)+I_0'^{(0)}+I_0'^{(-)}+I_0'^{(+)}
\end{split}
\end{align}
where
\begin{align}\label{0805}
\begin{split}
I_0'^{(0)}
&= -\frac{1}{8}\left[(n^{(0)})^2-2n^{(0)}(n-k)\right]\\
&= \frac{1}{4}n^{(0)}(n-k+1-n^{(0)})+\frac{1}{8}n^{(0)}(n^{(0)}-2) \\
I_0'^{(-)}
&= \begin{cases}
\frac{1}{4}k_0^{(-)}(n-k+1-k_0^{(-)})-\frac{1}{2}k_0^{(-)},
& \text{if $\lfloor k^{(-)}/(n-k)\rfloor$ is even};\\
\frac{1}{4}k_0^{(-)}(n-k+1-k_0^{(-)})+\frac{1}{4}(n-k)-\frac{1}{2}k_0^{(-)},
& \text{if $\lfloor k^{(-)}/(n-k)\rfloor$ is odd},
\end{cases} \\
I_0'^{(+)}
&= \begin{cases}
\frac{1}{4}k_0^{(+)}(n-k+1-k_0^{(+)}), & \text{if $\lfloor k^{(+)}/(n-k)\rfloor$ is even};\\
\frac{1}{4}k_0^{(+)}(n-k+1-k_0^{(+)})-\frac{1}{4}(n-k), & \text{if $\lfloor k^{(+)}/(n-k)\rfloor$ is odd}.
\end{cases}
\end{split}
\end{align}
Note that $I_0^{(0)}$ is a quadratic equation in $n^{(0)}$ which achieves
its maximum value at $n^{(0)}=n-k$.

Now we want to find the minimum value of $\deg_q(\rho')$ according the following three situations:
\begin{enumerate}
\item Suppose that $0\leq k<n/2$.
Then $k<n-k$, so we have $\lfloor k^{(-)}/(n-k)\rfloor=\lfloor k^{(+)}/(n-k)\rfloor=0$,
and hence
\begin{multline*}
I_0'^{(0)}+I_0'^{(-)}+I_0'^{(+)}
= \frac{1}{4}n^{(0)}(n-k+1-n^{(0)})+\frac{1}{4}k_0^{(-)}(n-k+1-k_0^{(-)})-\frac{1}{2}k_0^{(-)} \\
+\frac{1}{4}k_0^{(+)}(n-k+1-k_0^{(+)})+\frac{1}{8}n^{(0)}(n^{(0)}-2).
\end{multline*}
From Lemma~\ref{0621}, we can see that $I_0'^{(0)}+I_0'^{(-)}+I_0'^{(+)}$ achieves its minimum value at
$n^{(0)}=k^{(+)}=0$ i.e., $k^{(-)}=k$.
Then $k_0^{(+)}=0$, $k_0^{(-)}=k$, and
\[
\deg_q(\rho')
=\frac{1}{4}k(n-1)+\frac{1}{4}k(n-2k+1)-\frac{1}{2}k
=\frac{1}{2}k(n-k-1).
\]

\item Suppose that $n/2\leq k<2n/3$.
Then $n-k\leq k<2(n-k)$, and hence $\lfloor k^{(-)}/(n-k)\rfloor=0,1$,
$\lfloor k^{(+)}/(n-k)\rfloor=0,1$.
From (\ref{0805}) and Lemma~\ref{0621}, it is clear that $I_0'^{(0)}+I_0'^{(-)}+I_0'^{(+)}$
achieves its minimum value at $n^{(0)}=k^{(-)}=0$, $k^{(+)}=k$, i.e.,
$\lfloor k^{(-)}/(n-k)\rfloor=0$, $k_0^{(-)}=0$,
$\lfloor k^{(+)}/(n-k)\rfloor=1$, $k_0^{(+)}=2k-n$.
Then by (\ref{0806}) the minimum value of $\deg_q(\rho')$ is
\[
\frac{1}{4}k(n-1)+\frac{1}{4}(2k-n)(2n-3k+1)-\frac{1}{4}(n-k)
=\frac{1}{2}(n-k)(3k-n-1).
\]

\item Suppose that $2n/3\leq k<n$.
Then $0\leq (n-k)\leq k$ and $k-(n-k)\geq (n-k)$.
This means that in the interval $0\leq n^{(0)}\leq k$,
the quadratic function $I_0'^{(0)}$ achieves its minimum value at $n^{(0)}=k$.
Then it is not difficult to see that the minimum value of $I_0'^{(0)}+I_0'^{(-)}+I_0'^{(+)}$
occurs in one of the following two cases:
\begin{enumerate}
\item $n^{(0)}=k$, $k^{(-)}=k^{(+)}=0$, i.e., $k_0^{(-)}=k_0^{(+)}=0$ and
\[
I_0'^{(0)}+I_0'^{(-)}+I_0'^{(+)}
=-\frac{1}{8}(k^2-2k(n-k))
=\frac{1}{8}k(2n-3k)
\]

\item $n^{(0)}=2k-n$, $k^{(-)}=n-k$, $k^{(+)}=0$, i.e., $k_0^{(-)}=k_0^{(+)}=0$ and
\[
I_0'^{(0)}+I_0'^{(-)}+I_0'^{(+)}
=\frac{1}{8}k(2n-3k)+\frac{1}{8}(n-k)(5k-3n-2).
\]
\end{enumerate}
If $n\geq 7$, then $5k-3n-2\geq n/3-2\geq0$.
If $n\leq 5$, then the only solution for the inequality $2n/3\leq k<n$ is $n=5,k=4$
(note that $n$ is odd and $k$ is even).
Again, we have $5k-3n-2\geq 0$ if $n=5,k=4$.
Therefore, the minimum value of $I_0'^{(0)}+I_0'^{(-)}+I_0'^{(+)}$ occurs at
$n^{(0)}=k$, $k^{(-)}=k^{(+)}=0$ and hence by (\ref{0806})
\[
\deg_q(\rho')
=\frac{1}{4}k(n-1)+\frac{1}{8}k(2n-3k)
=\frac{1}{2}k(n-k-1)+\frac{1}{8}k(k+2).
\]
\end{enumerate}
\end{proof}

\subsection{Proof of Theorem~\ref{0611}}
\begin{proof}[Proof of Theorem~\ref{0611}]
The value of $\overline\deg_q(\SO_n)^k$ is obtained by Lemma~\ref{0801},
and the value of $\underline\deg_q(\SO_n)^k$ is obtained by Lemma~\ref{0802}.
\end{proof}

\bibliography{refer}
\bibliographystyle{amsalpha}

\end{document}